\documentclass[11pt,reqno]{amsart}

\usepackage{amsmath,amssymb,amsthm}
\usepackage{microtype}
\usepackage[margin=1in]{geometry}
\usepackage[hidelinks]{hyperref}
\hypersetup{
 pdftitle={Toral configuration entropy and the Erdos similarity conjecture},
 pdfauthor={Y. Mooroogen and A. Yavicoli},
 pdfkeywords={Erdos similarity problem, toral configuration entropy, countable sets, nonlinear images, pseudofunctions}
}
\usepackage{tikz}
\usepackage{flafter}

\theoremstyle{plain}
\newtheorem{theorem}{Theorem}[section]
\newtheorem{lemma}[theorem]{Lemma}
\newtheorem{proposition}[theorem]{Proposition}
\newtheorem{corollary}[theorem]{Corollary}
\theoremstyle{remark}
\newtheorem{remark}[theorem]{Remark}
\AtBeginDocument{\enlargethispage{5pt}}

\begin{document}
\raggedbottom

\title[Toral configuration entropy and Erd\H{o}s similarity]
{Toral configuration entropy and the Erd\H{o}s similarity conjecture}

\author{Y. Mooroogen}
\address{Department of Mathematics, The University of British Columbia, Vancouver, BC, Canada}
\email{yuveshenm@math.ubc.ca}

\author{A. Yavicoli}
\address{Department of Mathematics, The University of British Columbia, Vancouver, BC, Canada}
\email{yavicoli@math.ubc.ca}

\thanks{A.~Y. was supported in part by the Natural Sciences and Engineering Research
Council of Canada (NSERC), grants GR030571 and GR030540.}


\begin{abstract}
How small can an open set be if it intersects every translate
of a given finite set? We consider this question on $\mathbb T^J$
for a whole family of sets. Suppose that each member of a nonempty
compact family of compact sets contains $M\ge2$ points at mutual
distance at least $\rho>0$. If $H$ members suffice to approximate
all the others, up to translation, within Hausdorff distance
$\rho/(1000J)$, we can take an open set of measure
at most $(2\log(HM)+1)/M$ intersecting every translate of every member.
It also intersects every translate of each nonempty compact set within
Hausdorff distance $\rho/(2000J)$ of a member.

We apply this estimate to the Erd\H{o}s similarity problem on the
line. We recover the finite-spacing criterion and Bourgain's theorem
on sums of three infinite sets. For two summands we use finite
geometric progressions whose common ratio may tend to zero arbitrarily
fast. We construct compact countable sets $U,V$ for which neither
$U+V$ nor $U-V$ is measure universal. Both $U+V$ and $U-V$ fail
the finite-spacing and covering criteria, and the pair $U,V$ fails
the lacunary counting criterion.

We also consider images of products $A_1\times\cdots\times A_r$,
where each $A_i$ accumulates at zero and $r\ge q+2$. For a compact
family of maps $F$ we find a single compact subset of $[0,1]$ of
measure arbitrarily close to one containing no affine copy of any
of these images. We assume uniform bi-Lipschitz bounds in each
variable separately and write each $F$ as a sum of functions of at
most $q$ variables, with the same sets of variables for every $F$.

Finally, if $K$ is the support of a nonzero compactly supported
pseudofunction on the line, then on every nonempty relatively open
subset $U$ of $K$ the number of intervals of radius $r$ needed to
cover $U$, divided by $\log(1/r)$, tends to infinity as $r\downarrow0$.
\end{abstract}

\maketitle

\section{Introduction}\label{sec:intro}

Let $E\subseteq\mathbb R$ be measurable, with $m(E)>0$, where
$m$ denotes Lebesgue measure. Given $a_1,\ldots,a_n\in\mathbb R$,
can we find $x$ and $t\ne0$ such that
\[
                  x+ta_1,\ldots,x+ta_n\in E?
\]
By the Lebesgue density theorem we can take a bounded interval $I$
with $m(I\setminus E)<m(I)/(2n)$. Denote by $J$ the middle half
of $I$. For all sufficiently small $|t|$ we have $J+ta_i\subset I$
for $1\le i\le n$. Fix any such $t\ne0$. Which $x\in J$ do we
have to discard? For each $i$,
\[
 \{x\in J:x+ta_i\notin E\}=J\cap((I\setminus E)-ta_i).
\]
The union of these $n$ sets has measure at most
$n\,m(I\setminus E)<m(J)$, so any $x$ left in $J$ will do.

A set $A\subseteq\mathbb R$ is called \emph{measure universal} if
every measurable set of positive Lebesgue measure contains an affine
copy $x+tA$ of $A$, $t\ne0$. Thus every finite set is measure
universal. Erd\H{o}s \cite{Erdos} conjectured that these are the
only ones. We refer to \cite{JLM} for the history of this problem.
If some measurable set of positive measure contains no affine copy
of $A$, then we can find compact subsets of $[0,1]$ of measure
arbitrarily close to one with the same property
(Lemma~\ref{lem:density-amplification}).

How can we use finite subsets of $A$ to show that $A$ is not measure
universal? By a result of Kolountzakis and Chleb\'ik
\cite{Kolountzakis,Chlebik} it suffices to find $F_n\subseteq A$,
$\#F_n\to\infty$, such that
\[
 \log\frac{\operatorname{diam}F_n}{\operatorname{gap}F_n}
 =o(\#F_n),
\]
where $\operatorname{gap}F_n$ is the minimum distance between two
distinct points of $F_n$.

Consider for instance the first $J$ terms of a geometric
progression $F=\{\lambda,\lambda^2,\dots,\lambda^J\}$, where
$0<\lambda<1/2$. For $J\ge2$ the first gap is $\lambda(1-\lambda)$
and the last is $\lambda^{J-1}(1-\lambda)$. Hence
\[
 \frac1J\log\frac{\operatorname{diam}F}{\operatorname{gap}F}
 \ge \frac{J-2}{J}\log\frac1\lambda .
\]
Thus these sets do not satisfy the preceding condition as
$J\to\infty$. The smaller we take $\lambda$, the larger the
lower bound becomes. What information about $F$ have we lost by
considering just its diameter and its smallest gap? Among the
$J^2$ quotients $\lambda^i/\lambda^j$ there are precisely $2J-1$
different ones, since $1-J\le i-j\le J-1$. This number is the
same for every $\lambda$. We will use this observation to avoid
copies of a \emph{sum} of two sets.

The idea of counting phases associated to quotients comes from
Bourgain's proof that the sum of any three infinite sets is not
measure universal \cite{Bourgain} (see also
\cite[Section~7]{TaoToolkit}). We give a criterion in terms of
covering numbers which allows us to use this idea in other situations.

\subsection{Toral configuration entropy}
Let $F$ be a set of $M\ge2$ real numbers. For the moment let
us consider only affine copies $x+tF$ with $1\le t\le2$. We
would like to find an open set $G$ intersecting all these copies,
with $m(G\cap[0,1])$ as small as possible.

A first possibility is to take $G$ periodic, say of period $1/v$,
where $v>0$. It suffices then to find a small open subset of
$\mathbb T=\mathbb R/\mathbb Z$ intersecting all the translates
of $tvF$ modulo one, for all $t\in[1,2]$. This is what we do
in Remark~\ref{rem:recovery} to recover the finite-spacing criterion.

For sums of terms of the geometric progression it is convenient
to use several frequencies, one for each possible first power
at which two sums differ. Given $v=(v_1,\ldots,v_J)\in\mathbb R^J$,
consider the map $u\mapsto uv\bmod\mathbb Z^J$. The image of
$x+tF$ is the translate by $xv$ of the set
\[
 C_t(F,v)=\{tyv\bmod\mathbb Z^J:y\in F\}.
\]
Thus a set in $\mathbb T^J$ intersecting every translate of
$C_t(F,v)$ for all $t\in[1,2]$ gives, on taking its preimage,
a set intersecting the copies we are considering. We are free
to translate the set in the torus before taking its preimage.
Averaging over these translations we can arrange that the measure
of the preimage in $[0,1]$ is at most the measure of the set in
$\mathbb T^J$.

How do we choose $v$? On the one hand we want to have, for some
$\rho>0$,
\[
 d_\infty(tyv,ty'v)\ge\rho
 \quad\text{for all distinct }y,y'\in F\text{ and all }t\in[1,2],
\]
where $d_\infty$ is the maximum of the distances modulo one in
the $J$ coordinates. Note that we can use a different coordinate
for each pair $y,y'$. On the other hand we want to have few
different sets $C_t(F,v)$, up to translations and a small error.

More precisely, put $\eta=\rho/(1000J)$. Denote by $H$ the least
number of sets $C_{t_1}(F,v),\ldots,C_{t_H}(F,v)$, with $t_i\in[1,2]$,
such that for all $t\in[1,2]$ there are $i$ and $z\in\mathbb T^J$
satisfying
\[
 d_H(C_t(F,v),z+C_{t_i}(F,v))\le\eta.
\]
Here $d_H$ is the Hausdorff distance, i.e., each of the two sets
is contained in the closed $\eta$-neighbourhood of the other.
We call $\log H$ the toral configuration entropy at scale $\eta$.

Let us see why a logarithm appears. Fix one of these $H$ sets,
say $C_i=C_{t_i}(F,v)$. Take a partition of $\mathbb T^J$ into
half-open cubes of diameter less than $\rho$. Choose each cube
with probability $p$, independently, and call $Z$ the union of
the chosen cubes. Given $z\in\mathbb T^J$, the probability that
$z+C_i$ is disjoint from $Z$ is $(1-p)^M$, since its $M$ points
belong to different cubes.

There may be uncountably many such translates. Nevertheless,
to have a point in each of them it suffices to fix $c_i\in C_i$
and add to $Z$ the set
\[
 R_i+c_i,\qquad R_i=\{z\in\mathbb T^J:(z+C_i)\cap Z=\varnothing\}.
\]
In fact, if $z\in R_i$ we have added the point $z+c_i$ of $z+C_i$.
The expected measure of $R_i+c_i$ is the same as that of $R_i$,
which by Fubini is $(1-p)^M$. Hence the expected measure of
$Z\cup\bigcup_{i=1}^H(R_i+c_i)$ is at most
\[
 p+H(1-p)^M\le p+He^{-pM}.
\]
Taking $p=\log(HM)/M$ makes the second term on the right equal
to $1/M$. If $p\ge1$ we may of course take the whole torus.
In Lemma~\ref{lem:robust-toral} we have to estimate the measure
of a neighbourhood as well, since we have only approximated the
configurations. This accounts for the choice of $\eta$.

We obtain the following estimate (Theorem~\ref{thm:toral-entropy}).
For all $\lambda>0$ and $\sigma\in\{-1,1\}$ there exists an open
set $G\subseteq\mathbb R$ such that
\[
 m(G\cap[0,1])\le\min\left\{1,\frac{2\log(HM)+1}{M}\right\}
\]
and
\[
 G\cap(x+\sigma\lambda tF)\ne\varnothing
     \quad\text{for all }x\in\mathbb R\text{ and }t\in[1,2].
\]
Moreover, the same $G$ works if we move each point of $F$ by at
most $\eta/(4\|v\|_\infty)$ before applying the affine map.
The bound for the measure depends only on $H$ and $M$.

In particular, suppose that $A$ contains finite sets $F_n$ of
cardinality $M_n\to\infty$ and we can choose vectors $v_n$ so
that $\log H_n=o(M_n)$. We allow both $J$ and $\rho$ to depend
on $n$. Then $A$ is not measure universal. Indeed, given
$\varepsilon>0$ and $k\in\mathbb Z$, take $n=n(k)$ so large that
the bound above is less than $\varepsilon 2^{-|k|-3}$. Apply the
estimate to $F_{n(k)}$ with $\lambda=2^k$ and both signs. The
union of the open sets so obtained as $k$ varies has measure at
most $2\varepsilon\sum_{k\in\mathbb Z}2^{-|k|-3}=3\varepsilon/4$
in $[0,1]$. It intersects every affine copy of $A$, since every
nonzero dilation is of the form $\sigma2^kt$, with $1\le t<2$,
and $F_{n(k)}\subseteq A$. Removing the union from $[0,1]$ we
obtain a compact set of measure at least $1-\varepsilon$ containing
no affine copy of $A$.

We can also take a compact family of finite sets and count the
configurations for the whole family (Corollary~\ref{cor:joint-families}).
For instance, denote by $N(V,r)$ the least number of closed intervals
of radius $r$ needed to cover $V$. If
$\limsup_{r\downarrow0}N(V,r)/\log(1/r)=\infty$, then for the
families of bi-Lipschitz maps considered in
Lemma~\ref{lem:uniform-critical} we can find one compact subset
of $[0,1]$ of measure arbitrarily close to one containing no
affine copy of any of the images of $V$.

\subsection{Additive and nonlinear configurations}
Let us apply this to the example of the powers of $\lambda$.
For $J\ge3$ put
\[
 F^\pm=\{\lambda^i\pm\lambda^j:1\le i<j\le J\}.
\]
If $0<\lambda<1/2$ all the sums are different, since each power
of $\lambda$ is larger than the sum of the subsequent ones. We
would like to see the $\binom J2$ sums well separated in the
torus, even if $\lambda$ is very small. For this take
$v_k=1/(10\lambda^k)$ for all $1\le k\le J$.

Suppose now that $0<\lambda\le1/201$. Let $y,y'$ be
two sums corresponding to different pairs of indices, and let
$k$ be the first index for which the coefficients of $\lambda^k$
are different. We have
\[
 \frac{y-y'}{\lambda^k}=d+e,\quad
 |d|\in\{1,2\},\quad |e|\le2\sum_{l=1}^\infty\lambda^l
                         \le\frac1{100}.
\]
Here $d$ is the difference of the two coefficients of
$\lambda^k$. We have allowed for $|d|=2$ so as to include also the case
where $y,y'$ are two differences. Hence
$1/20\le|t(y-y')v_k|<1/2$ for all $t\in[1,2]$. In particular
the differences are all distinct as well, and we can take
$\rho=1/20$ in both cases.

A priori we have to determine the positions of $\binom J2$
points in $J$ coordinates. But
\[
 t(\lambda^i\pm\lambda^j)v_k
  =\frac{t}{10}\lambda^{i-k}\pm\frac{t}{10}\lambda^{j-k}.
\]
So it is enough to know, with an error of at most $\eta/2$,
the $2J-1$ numbers $\frac{t}{10}\lambda^l$ modulo one, for
$1-J\le l\le J-1$. In fact, divide the circle into
$\lceil2/\eta\rceil$ equal arcs. For each choice of arcs
containing these numbers which occurs for some $t$, keep one
such $t$. Two parameters giving the same choice of arcs give
configurations at Hausdorff distance at most $\eta$, by matching
the points corresponding to the same pair $i,j$. Since
$\eta=1/(20000J)$ we have
\[
 \log H\le (2J-1)\log\lceil2/\eta\rceil
            =O(J\log J)=o\left(\binom J2\right).
\]
Note that $\lambda$ does not appear in this estimate.

In Corollary~\ref{cor:lacunary-digits} we give a more general
version of this argument for lacunary digit expansions, in
terms of the quotients of the coefficients. As an application
we obtain another proof of Bourgain's theorem.

For sums of two sets, if $S$ contains an infinite geometric
progression $\{\lambda^j:j\ge1\}$, $0<\lambda<1$, and $T$ is
any infinite set, Burgin, Gao and Yip
\cite[Corollary~3.5]{BurginGaoYip} obtain a single compact subset
of $[0,1]$ of measure arbitrarily close to one containing neither
$P(S+T)$ nor $P(S-T)$ for any nonconstant real polynomial $P$.

Let us take $T=S$ and consider affine copies of $S+S$ and
$S-S$. Do we need an infinite geometric progression in $S$?
The preceding calculation shows that it suffices to have in $S$
finite sets of the form
\[
 x_n+c_n\{\lambda_n,\lambda_n^2,\ldots,\lambda_n^{J_n}\},
 \qquad c_n\ne0,\quad 0<\lambda_n\le\frac1{201},\quad J_n\to\infty.
\]
Indeed, taking $\lambda=\lambda_n$ and $J=J_n$ gives
$2x_n+c_n F^+\subseteq S+S$ and $c_n F^-\subseteq S-S$.
We replace $v$ by $v/c_n$ and use the fact that we count up to
translation. Thus neither $S+S$ nor $S-S$ is measure universal,
even if $\lambda_n$ tends to zero arbitrarily fast
(Corollary~\ref{cor:geometric-progressions}).

We have used $\binom J2$ pairs of indices, but we could have
taken only those with $1\le i\le m<j\le2m$, for $J=2m$. We still
have $m^2$ points and the same upper bound for the entropy.
Consequently, we can put the first $m$ terms of the progression
in a set $U$ and the other $m$ in another set $V$. Doing this
for each $m\ge4$, and adding zero to both sets, we obtain
countable sets $U,V$ such that neither $U+V$ nor $U-V$ is
measure universal.

How sparse can we take $U$ and $V$? In
Theorem~\ref{thm:strict-twofold-example} we choose the first
terms and the ratios so that both sets are compact and
\emph{superlacunary}, i.e., in each set the ratios of consecutive
positive elements, in decreasing order, tend to zero. Moreover,
no sequence of finite subsets of either $U+V$ or $U-V$ satisfies
the gap condition of \cite[Theorem~1.3]{BurginGaoYip}. Writing
$I_{s,W}=[e^{-(s+W)},e^{-s}]$ we have
\[
 \sup_{s\in\mathbb R}\#(U\cap I_{s,W})\,\#(V\cap I_{s,W})=o(W)
                          \quad\text{as }W\to\infty .
\]
Taking $s=0$, we see that the counting hypothesis of
\cite[Theorem~3.4]{BurginGaoYip} fails for $U,V$. See
Remark~\ref{rem:twofold-comparison} for the question of passing
to subsets or writing the sets as sums in a different way.

Here it is essential to distinguish between measure arbitrarily
close to one in $[0,1]$ and measure one in $[0,1]$. Indeed, let
$A$ be countable. If $E$ has full measure in $\mathbb R$, then
so does $\bigcap_{a\in A}(E-ta)$ for every fixed $t\ne0$. For
all $x$ in this intersection we have $x+tA\subseteq E$.

If $A$ is also bounded and nonempty and $E\subseteq[0,1]$ has
measure one, choose $t>0$ with $t\operatorname{diam} A<1$. Then
$x+tA\subseteq(0,1)$ for all $x$ in the nonempty interval
$(-t\inf A,1-t\sup A)$. Removing from this interval the null sets
$([0,1]\setminus E)-ta$ for all $a\in A$ leaves a set of positive
measure, and each remaining $x$ satisfies $x+tA\subseteq E$.

We give another application in which the terms we count need
not be powers of the same number. Burgin, Gao and Yip
\cite[Theorem~1.5]{BurginGaoYip} proved that given arbitrary
infinite subsets $A_1,\ldots,A_{d+2}$ of the line there is a
compact subset of $[0,1]$ of measure arbitrarily close to one
containing no $P(A_1+\cdots+A_{d+2})$, for any nonconstant real
polynomial $P$ of degree at most $d$. They do not need any
hypothesis on $P'$.

Consider, for instance, the following question. If $A_1,\ldots,A_4$
all accumulate at zero, is
\[
              (1+A_1+A_2)(1+A_3+A_4)
\]
measure universal? The map $(x_1,\ldots,x_4)\mapsto
(1+x_1+x_2)(1+x_3+x_4)$ is not a function of the sum of the four
variables. In fact $(0,0,0,0)$ and $(t,0,-t,0)$ have the same
sum, and their images are $1$ and $1-t^2$.

We show that the answer is negative. We choose $n$ points in
each $A_i$ giving $n^4$ distinct products. On expanding, each
of the terms takes at most $n^2$ values since it involves at most
two variables. We use $4n$ coordinates to separate the products,
so we have to determine only $O(n^3)$ phases.

More generally, let $F$ be a sum of functions of at most $q$
of the $r$ variables each. We say that $F$ has interaction order
at most $q$. The same count gives $O(n^{q+1})$ phases and a bound
of $O(n^{q+1}\log n)$ for the entropy. We want this to be $o(n^r)$,
which explains the assumption $r\ge q+2$. In order to obtain
$n^r$ distinct values and separate them we assume that $F$ is
uniformly bi-Lipschitz in each variable separately. We need no
differentiability.

Under these assumptions, if $A_1,\ldots,A_r$ accumulate at zero,
the image by $F$ of their Cartesian product restricted to any
sufficiently small cube about the origin is not measure universal
(Theorem~\ref{thm:low-interaction-nonlinear}). Suppose the maps
form a compact family in the uniform norm, with the same
bi-Lipschitz constants and the same sets of variables in the
decomposition. For each such cube we find a single compact subset
of $[0,1]$ of measure arbitrarily close to one containing no
affine copy of any of the corresponding images.

\subsection{Pseudofunction supports and local covering growth}
A compactly supported distribution $S$ on $\mathbb R$ is a
\emph{pseudofunction} if its Fourier transform tends to zero at
infinity. A finite Borel measure with this decay is called a
\emph{Rajchman measure}. In particular any compactly supported
Rajchman measure is a pseudofunction.
For a nonzero pseudofunction with support $K$,
Proposition~\ref{prop:rajchman} proves that
\[
 \lim_{r\downarrow0}\frac{N(U,r)}{\log(1/r)}=\infty
 \quad\text{for every nonempty relatively open }U\subseteq K.
\]
In particular, a compact set which can be covered by
$O(\log(1/r))$ intervals of radius $r$, even along a sequence
$r\to0$, cannot be the support of such a distribution.

We point out why it is useful to prove a local result even to
obtain the result for $K$. Using Fourier decay and simultaneous
approximation we first get
\[
     \liminf_{r\to0}\frac{N(U,r)}{\log(1/r)}\ge\frac1{2\log32}.
\]
Since $K$ has no isolated points (Lemma~\ref{lem:pf-localization}),
given $p\ge2$ we can choose $p$ distinct points of $U$ and
relatively open neighbourhoods $U_1,\ldots,U_p$ of these points
contained in $U$, of radii less than one third of the minimum
distance between the chosen points. For all sufficiently small
$r$, an interval of radius $r$ intersects at most one of them.
Hence $N(U,r)\ge\sum_{i=1}^pN(U_i,r)$. Applying the above estimate
to each $U_i$ we obtain the lower bound $p/(2\log32)$ for the
liminf on $U$, and $p$ is arbitrary.

To deduce that $K$ is not measure universal we can now apply
the critical covering criterion. For this conclusion alone, the
fact that $K$ is perfect suffices and gives more. Indeed, Yavicoli
\cite{YavicoliPerfect} proved that given any uncountable analytic
set $A\subset\mathbb R$ there is a null $F_\sigma$ set $B$ with
$f(A)+B=\mathbb R$ for every nonconstant real analytic function
$f$ on an open interval containing $A$. Here an analytic set is a
continuous image of a complete separable metric space. We may
take $A=K$, since a nonempty compact perfect subset of the line
is uncountable. Taking $f(u)=tu$, $t\ne0$, we can write
$-x=ta+b$ with $a\in K$ and $b\in B$. Thus $x+tK$ intersects $-B$,
so the set $\mathbb R\setminus(-B)$ has full measure and contains
no affine copy of $K$.
The covering estimate does not use this result.

\subsection{Notation}
We denote Lebesgue measure by $m$ or $|\cdot|$, and write
$A+B=\{a+b:a\in A,\ b\in B\}$. As usual a null set is a set of
measure zero, a conull set is the complement of a null set and
an $F_\sigma$ set is a countable union of closed sets. All logarithms
are natural. We write $X\lesssim Y$ if $X\le CY$, indicating by a
subscript any dependence of the constant on a parameter. We use
$X\asymp Y$ if $X\lesssim Y\lesssim X$, and $X=O(Y)$ if
$|X|\lesssim Y$.

The proof of the toral estimate in Section~\ref{sec:toral} uses
only Lemma~\ref{lem:density-amplification} of
Section~\ref{sec:prelim}. In particular, we can deduce the
finite-spacing criterion from it (Remark~\ref{rem:recovery}).
For the converse question see the countable example in
Section~\ref{sec:applications} and the perfect sets in
Appendix~\ref{sec:structural-examples}, one of which is rationally
independent and another of which has critical logarithmic covering
growth. Section~\ref{sec:pseudofunction} is devoted to
pseudofunctions.

\section{Finite spacing and covering profiles}\label{sec:prelim}

For a bounded set $A\subset\mathbb R$ and $r>0$, let $N(A,r)$
be the least number of closed intervals of radius $r$ that cover
$A$, with $N(\varnothing,r)=0$. If $F$ is finite, we denote its
cardinality by $\#F$; when $\#F\ge2$, its smallest gap and diameter
are denoted by $\operatorname{gap}F$ and $\operatorname{diam}F$.
A finite subset of a metric space is $r$-separated if the distance
between any two distinct points is at least $r$.

We first recall why, if a set of positive measure contains no
affine copy of $A$, we can find such sets of measure arbitrarily
close to one in the unit interval.

\begin{lemma}[Reduction to compact subsets of the unit interval]\label{lem:density-amplification}
If $A\subseteq\mathbb R$ is not measure universal, then for every
$\varepsilon\in(0,1)$ there is a compact set $E\subseteq[0,1]$ with
$m(E)\ge1-\varepsilon$ which contains no affine copy of $A$.
\end{lemma}

\begin{proof}
Let $X$ be a measurable set of positive measure containing no
affine copy of $A$. By the Lebesgue density theorem there is a
nondegenerate compact interval $I$ such that
$m(X\cap I)>(1-\frac{\varepsilon}{2})m(I)$. The increasing affine
bijection from $I$ onto $[0,1]$ maps $X\cap I$ onto a set of
measure greater than $1-\frac{\varepsilon}{2}$ which still
contains no affine copy of $A$. By inner regularity it contains
a compact set of measure at least $1-\varepsilon$.
\end{proof}

\subsection{Finite spacing and critical covering growth}

\begin{theorem}[Kolountzakis--Chleb\'ik finite-spacing criterion]
\label{thm:kolountzakis}
Let $A\subseteq\mathbb R$ be an infinite set, and suppose that there are
finite sets $F_j\subseteq A$ with $\#F_j\to\infty$ such that
$$
 \frac{1}{\#F_j}\log\frac{\operatorname{diam}F_j}{\operatorname{gap}F_j}\to0.
$$
Then $A$ is not measure universal.
\end{theorem}

For $A$ bounded this is \cite[Theorem~15]{Chlebik} (see also
\cite[Theorem~3]{Kolountzakis} and \cite[Theorem~1.1]{KolountzakisCantor}).
To pass from one formulation to the other put
$\delta_j = \operatorname{gap}F_j/\operatorname{diam}F_j$ and observe that
\[
 -\log\delta_j = o(\#F_j)
       \quad\Longleftrightarrow\quad
             \delta_j^{1/\#F_j} \longrightarrow 1.
\]
Equivalently, $\delta_j \ge (1-\sigma_j)^{\#F_j}$ for some
$\sigma_j \to 0$. Of course if $A$ is unbounded there is nothing
to prove, since $[0,1]$ contains no affine copy of $A$. We will
give another proof in Remark~\ref{rem:recovery} using
Theorem~\ref{thm:toral-entropy}.

Suppose for the moment that, in looking for $F_j$, we use the
rather crude estimate $\operatorname{diam}F_j \le \operatorname{diam}A$.
This leads to the following sufficient condition, which we call
the critical covering condition for a bounded set $A$,
\begin{equation}\label{eq:critical-covering}
 \limsup_{r\downarrow0}\frac{N(A,r)}{\log\frac1r}=\infty.
\end{equation}
The upper logarithmic box dimension of a bounded nonempty set is
\[
 \overline{\dim}_{\mathrm B}^{\log}A
 =\limsup_{r\downarrow0}\frac{\log N(A,r)}{\log\log(1/r)}.
\]

\begin{theorem}[Critical covering growth]\label{thm:critical-covering}
Let $A\subseteq\mathbb R$ be a bounded set satisfying
(\ref{eq:critical-covering}). Then for every $\varepsilon\in(0,1)$ there
is a compact set $E_\varepsilon\subseteq[0,1]$ of measure at
least $1-\varepsilon$ containing no affine copy of $A$. In
particular, this is the case if $\overline{\dim}_{\mathrm B}^{\log}A>1$.
\end{theorem}

\begin{proof}
Set $D = \operatorname{diam}A$, which is positive by
\eqref{eq:critical-covering}. Choose $r_j \downarrow 0$ along
which the quotient in \eqref{eq:critical-covering} tends to
infinity. For $F_j$ take any maximal $r_j$-separated subset of $A$.
It is finite since $A$ is bounded. The intervals of radius $r_j$
centred at the points of $F_j$ cover $A$, since otherwise we could
add to $F_j$ any point of $A$ left uncovered. Thus
$\#F_j \ge N(A,r_j) \to \infty$ and, as
$\operatorname{gap}F_j \ge r_j$,
$$
 \frac{1}{\#F_j}\log\frac{\operatorname{diam}F_j}{\operatorname{gap}F_j}
 \le\frac{\log\frac{D}{r_j}}{N(A,r_j)}\to0.
$$
Theorem~\ref{thm:kolountzakis} and Lemma~\ref{lem:density-amplification}
give the desired set. For the last assertion take
$1 < s < \overline{\dim}_{\mathrm B}^{\log} A$. Then for arbitrarily
small $r>0$,
\[
 \frac{N(A,r)}{\log(1/r)} \ge \left(\log\frac1r\right)^{s-1},
\]
which gives \eqref{eq:critical-covering}.
\end{proof}

\subsection{Local covering profiles}

Suppose $X$ contains a large finite set $F$ in a very short
interval. At a fixed scale a single interval of the cover may
contain all of $F$. But we can translate and dilate $F$ to
have endpoints $0$ and $1$ without changing the quotient of its
diameter by its smallest gap. We would like a covering number
which takes all these changes of scale into account.

Given a nonempty set $X\subseteq\mathbb R$ and $T>0$, let
\begin{equation}\label{eq:local-log-profile}
       \mathcal A_X(T) = \sup_I N(X\cap I,e^{-T}|I|),
\end{equation}
where $I$ runs through the bounded nondegenerate intervals intersecting
$X$. Thus we first rescale $I$ to have length one and then count
intervals of radius $e^{-T}$. In particular this quantity, which we
call the local logarithmic covering profile, is the same for $X$
and for any affine copy of $X$.

Given $X \ne \varnothing$ we also consider the corresponding
finite-packing profile
\[
 \Pi_X(T) = \max\{\#F : F\subseteq X,\ F\text{ finite},\
             \#F \ge 2,\ \operatorname{diam}F \le e^T\operatorname{gap}F\},
\]
with the convention that the maximum is $1$ if there are no such
sets. Indeed, ordering the points of $F$ we see that
\[
      (\#F-1)\operatorname{gap}F \le \operatorname{diam}F
                               \le e^T\operatorname{gap}F,
\]
so the maximum is at most $1+e^T$.

\begin{lemma}[Covering--packing comparison]
\label{lem:local-log-profile-comparison}
For every nonempty $X\subseteq\mathbb R$ and every $T>\log3$,
\begin{equation}\label{eq:profile-comparison}
\Pi_X(T-\log3)\le\mathcal A_X(T)\le\Pi_X(T).
\end{equation}
Consequently, $\limsup_{T\to\infty}\frac{\mathcal A_X(T)}{T}=\infty$ if
and only if $\limsup_{T\to\infty}\frac{\Pi_X(T)}{T}=\infty$.
\end{lemma}

\begin{figure}[htbp]
\centering
\begin{tikzpicture}[scale=0.1]
 \foreach \x in {5,9,20,22,40,52,70,83,86,104,117}
  \fill (\x,0) circle (0.5);
 \foreach \x/\y in {3/3,16/5,31/3,43/5,54/3,66/5,79/3,95/5,112/3} {
  \fill (\x,0) circle (1);
  \draw[|-|] (\x-10,\y)--(\x+10,\y);
 }
\end{tikzpicture}
\caption{A finite set $X\cap I$, in which the points of a maximal
$r$-separated subset $F$ are drawn as larger dots. The closed intervals of
radius $r$ centered at the points of $F$ cover all of $X\cap I$.}
\label{fig:separated}
\end{figure}
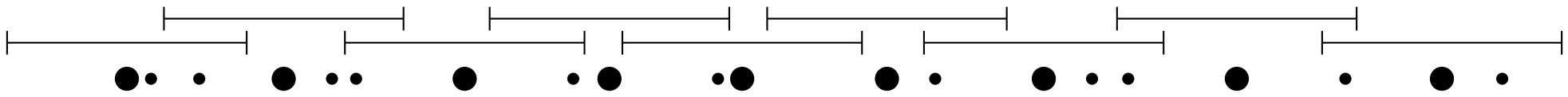

\begin{proof}
Let us prove the first inequality. We can assume
$\Pi_X(T-\log 3) \ge 2$, since $\mathcal A_X(T) \ge 1$.
Take $F$ realising the maximum in the definition of
$\Pi_X(T-\log 3)$ and let $I = [\min F,\max F]$. The reason for
the $\log 3$ is that we want an interval of \emph{diameter}
$2e^{-T}|I|$ to contain at most one point of $F$. Indeed,
\[
       2e^{-T}|I| = 2e^{-T}\operatorname{diam}F
                  \le \tfrac23\operatorname{gap}F,
\]
so $\mathcal A_X(T) \ge N(X\cap I,e^{-T}|I|) \ge \#F$.

Conversely, fix $I$ as in \eqref{eq:local-log-profile} and take a
maximal $r$-separated subset $F$ of $X\cap I$, where $r=e^{-T}|I|$.
As before $N(X\cap I,r) \le \#F$ (Figure~\ref{fig:separated}).
If $\#F \ge 2$, then
\[
       \frac{\operatorname{diam}F}{\operatorname{gap}F}
                    \le \frac{|I|}{r} = e^T.
\]
In either case $\#F\le\Pi_X(T)$. This proves the second inequality
on taking the supremum over $I$. To see the last assertion, apply
the first inequality with $T+\log3$ in place of $T$. Then
\[
 \frac{\mathcal A_X(T)}{T}\le\frac{\Pi_X(T)}{T}
 \le\frac{\mathcal A_X(T+\log3)}{T+\log3}\left(1+\frac{\log3}{T}\right).
\]
In particular the two upper limits are equal.
\end{proof}

In particular, for $X$ infinite the hypothesis of
Theorem~\ref{thm:kolountzakis} is equivalent to
\[
        \limsup_{T\to\infty}\frac{\Pi_X(T)}{T} = \infty,
\]
or equivalently, by Lemma~\ref{lem:local-log-profile-comparison},
with $\mathcal A_X$ in place of $\Pi_X$.

Indeed, how small can we take $T$ if we want to count a given
$F$ in $\Pi_X(T)$? For $\#F\ge3$ the answer is
\[
 T(F)=\log\frac{\operatorname{diam}F}{\operatorname{gap}F}
             \ge\log(\#F-1).
\]
So if $F_n$ are as in the theorem we have $T_n:=T(F_n)\to\infty$
(discarding finitely many $n$), and
\[
        \frac{\Pi_X(T_n)}{T_n}\ge\frac{\#F_n}{T(F_n)}\to\infty.
\]
Conversely take $T_n\to\infty$ with $\Pi_X(T_n)/T_n\to\infty$.
Since $\Pi_X(T_n)\to\infty$, for all large $n$ we can take
$F_n$ with $\#F_n=\Pi_X(T_n)$ and $T(F_n)\le T_n$. Hence
\[
   \frac1{\#F_n}\log\frac{\operatorname{diam}F_n}{\operatorname{gap}F_n}
   \le \frac{T_n}{\Pi_X(T_n)} \longrightarrow 0.
\]
Thus either condition implies that $X$ is not measure universal.

\section{Toral configuration entropy}\label{sec:toral}

\subsection{Configuration entropy and affine copies}

Recall that on $\mathbb T^J = (\mathbb R/\mathbb Z)^J$ we take
\[
 d_\infty(z,w) = \max_{1 \le i \le J}\min_{k \in \mathbb Z}|z_i-w_i-k|.
\]
Thus a ball of radius $r < 1/2$ is a cube of side $2r$. We denote
normalised Haar measure by $m_J$ (Lebesgue measure on $[0,1)^J$),
and write $\|v\|_\infty = \max_i |v_i|$ for $v \in \mathbb R^J$.

Consider for instance, on the circle,
\[
             C=\{0,1/4\},\qquad D=\{1/2,3/4\}.
\]
Since $D=C+1/2$, the translates of $C$ and of $D$ form the same
family, although the Hausdorff distance between $C$ and $D$ is
$1/4$. We recall that, for nonempty compact subsets of
a metric space $(X,d)$,
\[
  d_H(C,D)=\max\left\{\max_{x\in C}\min_{y\in D}d(x,y),
                       \max_{y\in D}\min_{x\in C}d(x,y)\right\}.
\]
So it is natural to take, for $C,D\subseteq\mathbb T^J$ nonempty
and compact, the \emph{shape distance}
\[
            d_{\mathrm{sh}}(C,D)=\min_{z\in\mathbb T^J}d_H(C,z+D).
\]
Indeed the function we are minimising is continuous since
$d_H(z+D,w+D)\le d_\infty(z,w)$. Hence by compactness we have
a minimum, which is zero precisely when the two sets are translates.
Also $d_H(C,z+D)=d_H(-z+C,D)$, so the shape distance is symmetric.
If $z$ gives the minimum for $C,D$ and $w$ for $D,E$, we have
\begin{align*}
 d_{\mathrm{sh}}(C,E)&\le d_H(C,z+w+E)\\
 &\le d_H(C,z+D)+d_H(z+D,z+w+E)\\
 &= d_{\mathrm{sh}}(C,D)+d_{\mathrm{sh}}(D,E).
\end{align*}
Thus we have a pseudometric, and a metric on identifying translates.

Suppose now that each member of a family $\mathcal C$ of nonempty
compact subsets of the torus contains $M$ points at mutual distance
at least $\rho$. We would like the centres of the balls used to
cover $\mathcal C$ to satisfy exactly the same condition. For this
reason we take them in $\mathcal C$. That is, we use an
\emph{internal cover} at radius $\eta$,
\[
 C_1,\ldots,C_H\in\mathcal C,\qquad
       \min_{1\le i\le H}d(C,C_i)\le\eta\quad\text{for all }C\in\mathcal C.
\]
Write $\mathcal N_H(\mathcal C,\eta)$ for the least $H$ when
$d=d_H$ and $\mathcal N_{\mathrm{sh}}(\mathcal C,\eta)$ when
$d=d_{\mathrm{sh}}$. We make the same definitions without any
separation assumption. Clearly
\[
  \mathcal N_{\mathrm{sh}}(\mathcal C,\eta)
               \le\mathcal N_H(\mathcal C,\eta)<\infty
\]
if $\eta>0$ and $\mathcal C$ is nonempty and compact in $d_H$.
We call $\log\mathcal N_{\mathrm{sh}}(\mathcal C,\eta)$ the
\emph{toral configuration entropy} of $\mathcal C$ at scale $\eta$.

For example let $F\subseteq\mathbb R$ be finite and nonempty,
and let $v\in\mathbb R^J$. Define
\[
 C_t(F,v)=\{tyv\bmod\mathbb Z^J:y\in F\}
            \quad\text{for all }t\in[1,2].
\]
For all $s,t\in[1,2]$, matching points corresponding to the same $y$ gives
\[
 d_H(C_t(F,v),C_s(F,v))\le
             |t-s|\,\|v\|_\infty\max_{y\in F}|y|.
\]
Thus $\{C_t(F,v):1\le t\le2\}$ is compact. If $\#F\ge2$ we
define the uniform toral separation by
\begin{equation}\label{eq:toral-separation}
 \rho(F,v) = \inf_{1 \le t \le 2}
 \min_{\substack{y,y' \in F\\y \ne y'}}d_\infty(tyv,ty'v).
\end{equation}
We shall use the word phase for a real number modulo one. A frequency
$\lambda \in \mathbb R$ determines the phase $t\lambda\bmod1$ at the
dilation parameter $t$.

For $A \subseteq [0,1]$ we consider the infimum
\begin{equation}\label{eq:localized-infimum}
 \mathfrak b(A) = \inf\{|G|:G \subseteq [0,3]\text{ relatively open},
 G \cap (x+tA) \ne \varnothing\text{ for all }(x,t) \in [0,1] \times [1,2]\}.
\end{equation}
Here we take $\inf\varnothing=+\infty$. Why $[0,3]$? We need
only consider points of $x+tA$, and $0\le x+ta\le 1+2=3$ for
our parameters. In Chleb\'ik's notation this gives
$\mathfrak b(A)=\mu_A(Q)$ for $Q=[0,1]\times[1,2]$
\cite[Section~1 and Proposition~1(viii)]{Chlebik}. Indeed, by
Proposition~1(viii) we may use open subsets of $\mathbb R$ in
the definition of $\mu_A(Q)$ and then intersect them with $[0,3]$.
Conversely, given a relatively open $G$ in \eqref{eq:localized-infimum},
for each of $0,3$ belonging to $G$ we can add an open interval
of length less than $\varepsilon$ about that endpoint. We get an
open subset of the line containing $G$ of measure at most
$|G|+2\varepsilon$.

\begin{lemma}[Localization]\label{lem:localization}
For $A \subseteq [0,1]$, we have $\mathfrak b(A) = 0$ if and only if $A$ is
not measure universal.
\end{lemma}

This equivalence is due to Chleb\'ik \cite[Proposition~1(xii) and
Theorem~2]{Chlebik}. We give the proof in order to show how one passes
from the parameters $(x,t) \in [0,1] \times [1,2]$ to all affine copies.

\begin{proof}
First let $\mathfrak b(A) = 0$ and $\varepsilon > 0$. List the triples
$(\sigma,n,k) \in \{-1,1\} \times \mathbb Z \times \mathbb Z$ as
$(\sigma_i,n_i,k_i)$, $i \ge 1$, and let $\lambda_i = \sigma_i2^{n_i}$. For
each $i$ there is a relatively open set $G_i \subseteq [0,3]$ which intersects
$x+tA$ for all $(x,t) \in [0,1] \times [1,2]$ and has
$|\lambda_i||G_i| < \varepsilon2^{-i-2}$, and as explained above $G_i$
lies in an open set $O_i \subseteq \mathbb R$ with
$|\lambda_i||O_i| < \varepsilon2^{-i-1}$. The open set
$$
 B = \bigcup_{i \ge 1}\lambda_i(k_i+O_i)
$$
has measure less than $\varepsilon$. We claim that $B$ intersects every
affine copy $x+tA$. Given $x \in \mathbb R$ and $t \ne 0$, choose the sign
$\sigma$ and the integer $n$ such that $\sigma2^n$ has the sign of $t$
and $2^n \le |t| \le 2^{n+1}$, and then choose the integer $k$ such that
$\sigma2^{-n}x-k \in [0,1]$. If $i$ is the index of the triple
$(\sigma,n,k)$, then
$$
 \lambda_i^{-1}(x+tA)-k_i = (\lambda_i^{-1}x-k_i)+\lambda_i^{-1}tA
$$
is one of the sets which $G_i$ intersects, since
$\lambda_i^{-1}x-k_i \in [0,1]$ and $\lambda_i^{-1}t \in [1,2]$.
Consequently $x+tA$ intersects $\lambda_i(k_i+G_i) \subseteq B$. It follows
that the compact set $[0,1]\setminus B$ has measure greater than
$1-\varepsilon$ and contains no affine copy of $A$. Hence $A$ is
not measure universal.

Conversely, suppose that $A$ is not measure universal. By Lemma~\ref{lem:density-amplification}, for every $\varepsilon \in (0,1)$ there
is a compact set $E \subseteq [0,1]$ with $m(E) \ge 1-\varepsilon$
containing no affine copy of $A$. Since $3E = \{3e:e \in E\}$ also contains
no affine copy of $A$, the relatively open set $[0,3]\setminus3E$
intersects every
set $x+tA$ with $(x,t) \in [0,1] \times [1,2]$, because these sets lie in
$[0,3]$. Its measure is $3(1-m(E)) \le 3\varepsilon$, and hence
$\mathfrak b(A) = 0$.
\end{proof}

\begin{lemma}[Transversals for perturbed toral configurations]\label{lem:robust-toral}
Let $\mathcal C$ be a nonempty family of nonempty compact subsets of
$\mathbb T^J$ which is compact with respect to $d_H$. Suppose that each
member of $\mathcal C$ contains $M \ge 2$ points whose mutual distances are
at least $\rho$, where $0 < \rho \le \frac{1}{2}$. Let
$\eta = \frac{\rho}{1000J}$ and
$H = \mathcal N_{\mathrm{sh}}(\mathcal C,\eta)$, and put
$$
 \beta = \min\left\{1,\frac{2\log(HM)+1}{M}\right\}.
$$
Then there is an open set $Q \subseteq \mathbb T^J$ with $m_J(Q) \le \beta$
which intersects every translate of every nonempty compact set
$D \subseteq \mathbb T^J$ such that
$d_{\mathrm{sh}}(D,C) \le \frac{\eta}{2}$ for some $C \in \mathcal C$.
\end{lemma}

\begin{proof}
Let us first disregard the perturbations. Suppose we select each
cube of a sufficiently fine partition of the torus with probability
$p$, independently of the other cubes. Fix one of the $H$ members
$C_i$ of a cover and $z \in \mathbb T^J$. At least $M$ distinct
cubes intersect $z+C_i$. Hence the probability that none of the
selected cubes intersects $z+C_i$ is at most $(1-p)^M$. For each
such $z$ we add one point of $z+C_i$. How large is the set of
points we add? If we fix $c_i\in C_i$ and always take $z+c_i$,
translation invariance and Fubini's theorem give the same upper
bound $(1-p)^M$ for its expected measure
(see Figure~\ref{fig:torus}). Summing over $i$ gives at most
$H e^{-pM}$, which suggests choosing $p$ so that $H e^{-pM}=1/M$.

How close does the cover have to be? Given $D$ as in the lemma
we can choose $C$ and then $C_i$ with
\[
   d_{\mathrm{sh}}(D,C)\le\eta/2,\qquad
   d_{\mathrm{sh}}(C,C_i)\le\eta .
\]
Thus if a set intersects every translate of each $C_i$, its open
$2\eta$-neighbourhood intersects every translate of $D$. We have
to estimate the measure of this neighbourhood.

\begin{figure}[htbp]
\centering
\begin{tikzpicture}[font=\small,scale=4.6]
 \draw (0,0) rectangle (1,1);
 \draw[black!45] (0,0)--(1,0.4);
 \draw[black!45] (0,0.4)--(1,0.8);
 \draw[black!45] (0,0.8)--(0.5,1);
 \draw[black!45] (0.5,0)--(1,0.2);
 \draw[black!45] (0,0.2)--(1,0.6);
 \draw[black!45] (0,0.6)--(1,1);
 \foreach \x/\y in {0.3/0.12,0.9/0.36,0.7/0.68,0.6/0.04,0.45/0.38}
   \fill (\x,\y) circle (0.016);
 \node at (0.5,-0.09) {(a)};
 \begin{scope}[shift={(1.45,0)}]
 \foreach \i/\j in {5/5,1/6,2/3,7/5,0/1,4/7,6/6,1/2,5/1,3/5}
   \fill[black!22] ({\i/8},{\j/8}) rectangle ({(\i+1)/8},{(\j+1)/8});
 \foreach \i in {0,...,8} {
   \draw[black!40] ({\i/8},0)--({\i/8},1);
   \draw[black!40] (0,{\i/8})--(1,{\i/8});
 }
 \draw (0,0) rectangle (1,1);
 \foreach \x/\y in {0.3/0.12,0.9/0.36,0.7/0.68,0.6/0.04,0.45/0.38}
   \fill (\x,\y) circle (0.016);
 \foreach \x/\y in {0.64/0.32,0.24/0.56,0.04/0.88,0.94/0.24,0.79/0.58}
   \draw[fill=white] (\x,\y) circle (0.016);
 \draw (0.24,0.56) circle (0.045);
 \node at (0.5,-0.09) {(b)};
 \end{scope}
\end{tikzpicture}
\caption{The construction in the proof of Lemma~\ref{lem:robust-toral},
for $J=2$ and $M=5$, with the grid drawn coarser for clarity.
In (a) the line $u\mapsto uv$ winds around the
torus and carries the five points of a configuration $C_t(F,v)$. In (b)
the shaded cubes are the selected ones. The translate of the
configuration drawn with filled dots has a point in a selected cube. The
translate drawn with open dots is disjoint from the selected cubes.
We add the circled point of this translate to $P$.}
\label{fig:torus}
\end{figure}
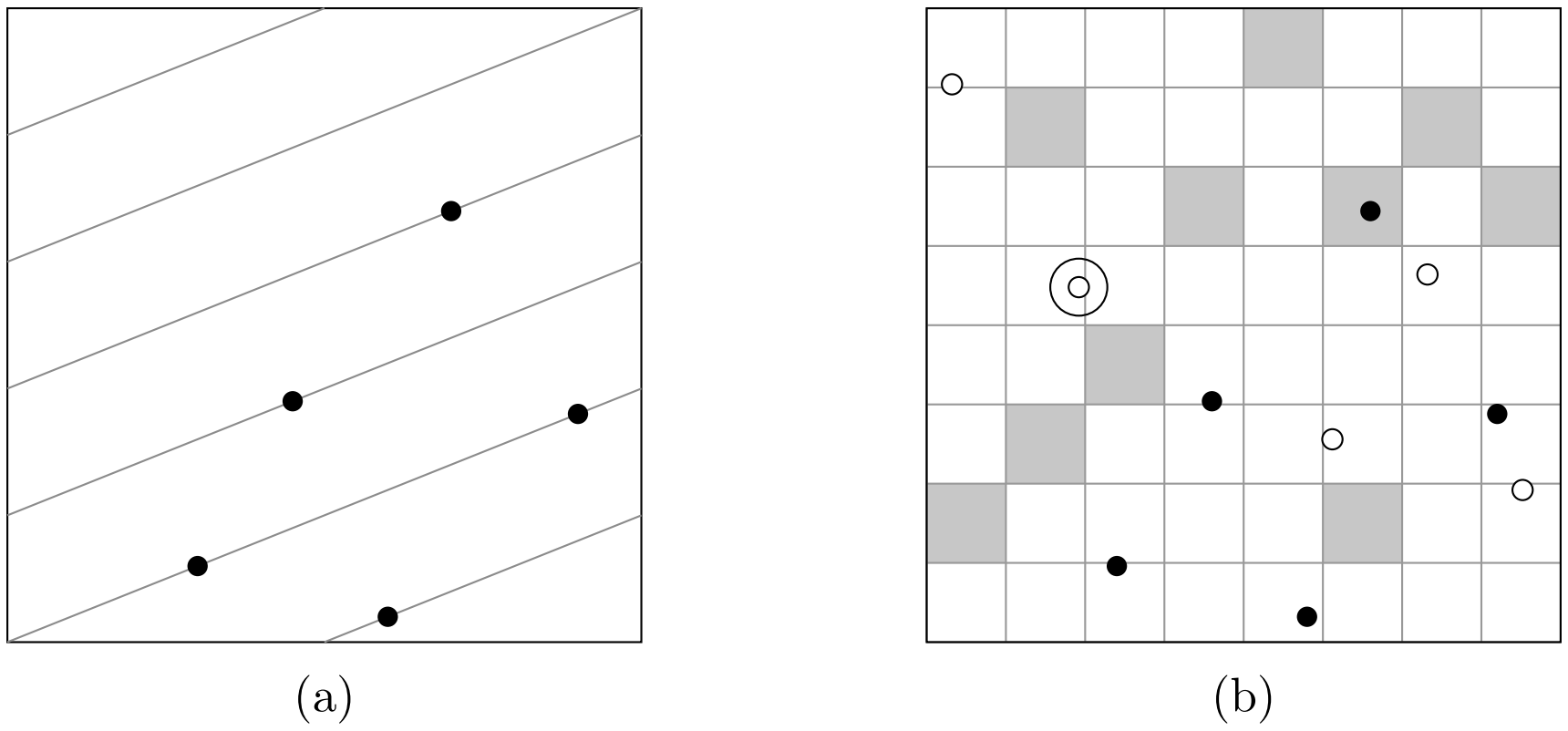

Put $p = \log(HM)/M$. If $2p+1/M \ge 1$ we can take
$Q = \mathbb T^J$, so assume $2p+1/M < 1$. In particular
$0 < p < 1/2$. Take an internal cover $C_1,\dots,C_H$ at radius
$\eta$ for $d_{\mathrm{sh}}$ and choose $c_i \in C_i$ for each $i$.
Fix also $M$ points of each $C_i$ at mutual distance at least $\rho$.

Partition $\mathbb T^J$ into half-open cubes of side
$h = 1/\lceil 20/\rho\rceil$, so
$\rho/21 \le h \le \rho/20$. Select each cube independently with
probability $p$ and let $Z$ be the union of the closures of the
selected cubes. We write $S^{(a)}$ for the closed
$a$-neighbourhood of $S$ and
\[
 d_\infty(S,S') = \inf\{d_\infty(s,s') : s \in S,\ s' \in S'\},
 \qquad \inf\varnothing = \infty .
\]
In particular, this distance is zero as soon as $S$ and $S'$ have
a point in common. Let
$$
 R_i = \{z \in \mathbb T^J:d_\infty(z+C_i,Z) \ge 4\eta\}
$$
for $1 \le i \le H$, and
$$
 P = Z^{(4\eta)} \cup \bigcup_{i = 1}^H(R_i+c_i).
$$
Notice that $R_i$ is closed. When $Z\ne\varnothing$ the distance
in its definition changes by at most $d_\infty(z,z')$ when we
replace $z$ by $z'$, and if $Z=\varnothing$ we have $R_i=\mathbb T^J$.
Hence $P$ is closed. By construction it contains the point $z+c_i$
for $z\in R_i$, whereas if $z\notin R_i$ the set $z+C_i$ already
intersects $Z^{(4\eta)}$. Why take $4\eta$ here? If $z\in R_i$,
then $z'+C_i$ is disjoint from $Z$ whenever $d_\infty(z,z')\le2\eta$.

We will estimate the measure of $P^{(2\eta)}$. Let us first see
why we took $\eta$ of the order of $\rho/J$. In passing to the
$6\eta$-neighbourhood of a cube its side goes from $h$ to
$h+12\eta$, so its measure is multiplied by $(1+12\eta/h)^J$.
Since $12\eta/h \le 252/(1000J)$, summing over the $h^{-J}$ cubes
and recalling that each is chosen with probability $p$, we have
$$
 \mathbb Em_J(Z^{(6\eta)}) \le p\left(1+\frac{12\eta}{h}\right)^J
 \le pe^{\frac{252}{1000}} < 2p.
$$
For the other part of $P$, fix $i$ and $z$. If $z \in R_i^{(2\eta)}$
then there is $z' \in R_i$ with $d_\infty(z,z') \le 2\eta$, whence
\[
 d_\infty(z+C_i,Z) \ge d_\infty(z'+C_i,Z)-2\eta \ge 2\eta.
\]
In particular, none of the cubes containing the translates by $z$
of the $M$ points we fixed in $C_i$ was selected. These cubes
are distinct since $h<\rho$. This gives
$\mathbb P(z \in R_i^{(2\eta)}) \le (1-p)^M$, and hence by Fubini
$$
 \mathbb Em_J(R_i^{(2\eta)})
 =\int_{\mathbb T^J}\mathbb P(z \in R_i^{(2\eta)})dm_J(z)
 \le(1-p)^M \le e^{-pM}.
$$
Since
$P^{(2\eta)} \subseteq Z^{(6\eta)} \cup \bigcup_i(R_i^{(2\eta)}+c_i)$, we
conclude that
$$
 \mathbb Em_J(P^{(2\eta)}) < 2p+He^{-pM} = 2p+\frac{1}{M},
$$
where the last equality holds because $e^{-pM} = \frac{1}{HM}$. We fix a
selection of cubes for which $m_J(P^{(2\eta)}) \le 2p+\frac{1}{M} = \beta$,
and for this selection we let
$$
 Q = \{w \in \mathbb T^J:d_\infty(w,P) < 2\eta\}.
$$
This is an open subset of $P^{(2\eta)}$, so $m_J(Q) \le \beta$.

It remains to verify the intersection property. First, every translate
$z+C_i$ of a member of the internal cover intersects $P$. Indeed, either
$d_\infty(z+C_i,Z) < 4\eta$, in which case some point of $z+C_i$ belongs to
$Z^{(4\eta)}$, or $z \in R_i$, in which case $z+c_i \in P$. Now let $D$ be
a nonempty compact set with $d_{\mathrm{sh}}(D,C) \le \frac{\eta}{2}$ for
some $C \in \mathcal C$, and let $w+D$ be a translate of $D$. There is an
index $i$ with $d_{\mathrm{sh}}(C,C_i) \le \eta$, and the triangle
inequality for the shape distance shows that
$d_{\mathrm{sh}}(w+D,C_i) \le \frac{3\eta}{2}$. Thus there is
$z \in \mathbb T^J$ with $d_H(w+D,z+C_i) \le \frac{3\eta}{2}$. The set
$z+C_i$ contains a point of $P$, and so some point of $w+D$ lies within
$\frac{3\eta}{2} < 2\eta$ of $P$, that is, in $Q$.
\end{proof}

\begin{theorem}[Toral configuration entropy criterion]
\label{thm:toral-entropy}
Let $F \subseteq \mathbb R$ be a set of cardinality $M \ge 2$, let $J \ge 1$,
and let $v \in \mathbb R^J$ satisfy $\rho(F,v) > 0$. Choose
$0 < \rho \le \rho(F,v)$, let $\eta = \frac{\rho}{1000J}$ and
$H = \mathcal N_{\mathrm{sh}}(\{C_t(F,v):1 \le t \le 2\},\eta)$, and put
$$
 \beta = \min\left\{1,\frac{2\log(HM)+1}{M}\right\}.
$$
Then for every $\lambda > 0$ and $\sigma \in \{-1,1\}$ there is an open set
$G \subseteq \mathbb R$ with $m(G \cap [0,1]) \le \beta$ which intersects the
set
$$
 x+\sigma\lambda t\{y+e_y:y \in F\}
$$
for all $x \in \mathbb R$, all $1 \le t \le 2$, and all choices of real
numbers $e_y$ with $|e_y| \le \frac{\eta}{4\|v\|_\infty}$. If
$F \subseteq A \subseteq [0,1]$, then
\begin{equation}\label{eq:shape-transversal-bound}
 \mathfrak b(A) \le 3\beta \le C\min\left\{1,\frac{\log(HM)}{M}\right\}
\end{equation}
with an absolute constant $C$. Consequently, a set
$X \subseteq \mathbb R$ is not measure universal if it contains finite
sets $F_n$ with $M_n = \#F_n \to \infty$ for which there are vectors
$v_n \in \mathbb R^{J_n}$ such that $\rho_n = \rho(F_n,v_n) > 0$ and
\begin{equation}\label{eq:toral-entropy-hypothesis}
 \log\mathcal N_{\mathrm{sh}}
 \left(\{C_t(F_n,v_n):1 \le t \le 2\},\frac{\rho_n}{1000J_n}\right)
 =o(M_n).
\end{equation}
\end{theorem}

\begin{proof}
We apply Lemma~\ref{lem:robust-toral} to the family
$\mathcal C = \{C_t(F,v):1 \le t \le 2\}$. This family is compact, each of
its members consists of $M$ points at mutual distance at least $\rho$,
and $\rho \le \frac{1}{2}$ because no two points of the torus are farther
apart than $\frac{1}{2}$ in the metric $d_\infty$. Let $Q$ be the open
set provided by the lemma. If $1 \le t \le 2$ and
$|e_y| \le \frac{\eta}{4\|v\|_\infty}$ for all $y \in F$, then the
perturbed configuration
$D = \{t(y+e_y)v\bmod\mathbb Z^J:y \in F\}$ satisfies
$$
 d_H(D,C_t(F,v)) \le 2\|v\|_\infty\max_{y \in F}|e_y| \le \frac{\eta}{2},
$$
and so every translate of $D$ intersects $Q$.

For $z\in\mathbb T^J$ consider the line
\[
     \ell_z(u)=z+\frac{\sigma u}{\lambda}v\bmod\mathbb Z^J,
                  \qquad G_z=\ell_z^{-1}(Q).
\]
Then $G_z$ is open. We chose the speed and direction of the line
so that, whatever $z$, we get exactly the increment defining $D$,
\[
    \ell_z\big(x+\sigma\lambda t(y+e_y)\big)
                =\ell_z(x)+t(y+e_y)v\bmod\mathbb Z^J .
\]
As $y$ runs through $F$ we obtain the translate $\ell_z(x)+D$,
which intersects $Q$. Hence $G_z$ has the required intersection
property for every $z$.

We are thus free to choose $z$ so as to make $m(G_z \cap I)$ small
on a given bounded interval $I$. For fixed $u$ the set of $z$'s
for which $u \in G_z$ is just a translate of $Q$, so by Fubini
$$
 \int_{\mathbb T^J}m(G_z \cap I)dm_J(z)
 =\int_Im_J\left(Q-\frac{\sigma u}{\lambda}v\right)du = m(I)m_J(Q).
$$
With $I = [0,1]$ this gives a $z$ for which
$m(G_z \cap [0,1]) \le m_J(Q) \le \beta$, as desired.

For \eqref{eq:shape-transversal-bound} apply the same argument to
$I = [0,3]$, with $\sigma = \lambda = 1$ and $e_y = 0$ for all $y$.
For the $z$ so obtained, $m(G_z \cap I) \le 3\beta$. Since
$x+tF \subseteq x+tA \subseteq I$ for $(x,t) \in [0,1] \times [1,2]$,
we can use $G_z \cap I$ in the definition of $\mathfrak b(A)$.
The second inequality follows from $HM \ge 2$.

Finally let $X$ be as in the last assertion. We can suppose $X$
bounded, since otherwise $[0,1]$ contains no affine copy of $X$. To
use the preceding estimate take $a,c \in \mathbb R$, $c \ne 0$, such
that $a+cX \subseteq [0,1]$. We must also change the frequencies,
replacing $v_n$ by $v_n/c$. Indeed,
$$
 C_t(a+cF_n,c^{-1}v_n) = tac^{-1}v_n+C_t(F_n,v_n),
$$
so all we have done is translate the configuration. In particular
neither the separation $\rho_n$ nor the covering number $H_n$ in
\eqref{eq:toral-entropy-hypothesis} has changed. Applying
\eqref{eq:shape-transversal-bound} with $\rho = \rho_n$ we obtain
\[
  \mathfrak b(a+cX) \le C\,\frac{\log H_n+\log M_n}{M_n} \to 0,
\]
since $\log H_n = o(M_n)$ and $M_n \to \infty$. Now apply
Lemma~\ref{lem:localization} and use the fact that $X$ and $a+cX$
have the same affine copies.
\end{proof}

Since $d_{\mathrm{sh}} \le d_H$, covering estimates in the Hausdorff
distance, in which no translations are allowed, may also be used in
Theorem~\ref{thm:toral-entropy}.

\begin{remark}[Recovery of finite spacing]\label{rem:recovery}
Let us see what we get if we use just one coordinate and choose
the frequency so small that we never have to reduce modulo one.
This will give another proof of Theorem~\ref{thm:kolountzakis}.

Let $D = \operatorname{diam}F$, $g = \operatorname{gap}F$ and take
$v = 1/(10D)$. Since we are allowed to translate the configurations,
we may assume that $\min F = 0$. Then for all $y \in F$ and
$1 \le t \le 2$ we have $0 \le tyv \le 1/5$. In particular
\[
   \rho(F,v) = \min_{1 \le t \le 2}\min_{y \ne y'}\frac{t|y-y'|}{10D}
                   =\frac{g}{10D}.
\]
How many values of $t$ do we need? Here
$\eta = \rho(F,v)/1000 = g/(10000D)$ and
\[
 d_H(C_t(F,v),C_{t'}(F,v))
       \le\max_{y \in F}\frac{y|t-t'|}{10D} \le \frac{|t-t'|}{10}.
\]
Hence we can take $t = 1+jg/(1000D)$, $0 \le j \le 1000D/g$,
$j \in \mathbb Z$. This gives
\[
       H \le 2+\frac{1000D}{g},\qquad \#F \le 1+\frac{D}{g},
\]
so $\log(H\#F) = O(1+\log(D/g))$. Thus given $F_j$ as in
Theorem~\ref{thm:kolountzakis} we get
\eqref{eq:toral-entropy-hypothesis}. In Section~\ref{sec:applications}
we will see what we gain by using several coordinates for sums and
differences of terms of a finite geometric progression.
\end{remark}

In the proof of Theorem~\ref{thm:toral-entropy} we used a compact
family parametrised by $t \in [1,2]$. What if we also allow $F$ to
vary? If the resulting family of configurations is compact and we
have the same $v$, $M$ and positive lower bound $\rho$ for all the
sets, we can apply Lemma~\ref{lem:robust-toral} to
the whole family at once. We will use this observation in
Lemma~\ref{lem:uniform-critical} and
Theorem~\ref{thm:low-interaction-nonlinear}.

\begin{corollary}[Compact families of finite sets]\label{cor:joint-families}
Let $\Omega$ be a nonempty compact metric space, let $M \ge 2$, and for
$\omega \in \Omega$ let $y_{\omega,1},\dots,y_{\omega,M}$ be pairwise
distinct real numbers which depend continuously on $\omega$. Put
$F_\omega = \{y_{\omega,1},\dots,y_{\omega,M}\}$. Let $v \in \mathbb R^J$
and $\rho > 0$ be such that $\rho \le \rho(F_\omega,v)$ for every
$\omega \in \Omega$, let $\eta = \frac{\rho}{1000J}$ and
$$
 H = \mathcal N_{\mathrm{sh}}(\{C_t(F_\omega,v):\omega \in \Omega,1 \le t \le 2\},\eta),
$$
and put $\beta = \min\{1,\frac{2\log(HM)+1}{M}\}$. Then for every
$\lambda > 0$ and $\sigma \in \{-1,1\}$ there is an open set
$G \subseteq \mathbb R$ with $m(G \cap [0,1]) \le \beta$ which intersects
$x+\sigma\lambda tF_\omega$ for all $x \in \mathbb R$, all $1 \le t \le 2$
and all $\omega \in \Omega$.
\end{corollary}

\begin{proof}
We cannot simply apply Theorem~\ref{thm:toral-entropy} to each
$F_\omega$, since the resulting open set could depend on $\omega$.
Instead, in the proof of the theorem, take
\[
     \mathcal C=\{C_t(F_\omega,v):(\omega,t)\in\Omega\times[1,2]\}.
\]
Matching the point corresponding to $y_{\omega,i}$ with that
corresponding to $y_{\omega',i}$, we have
\[
 d_H(C_t(F_\omega,v),C_s(F_{\omega'},v))
 \le \|v\|_\infty\max_{1\le i\le M}|ty_{\omega,i}-sy_{\omega',i}|.
\]
Thus $(\omega,t)\mapsto C_t(F_\omega,v)$ is continuous and
$\mathcal C$ is compact. By the separation hypothesis we can
apply Lemma~\ref{lem:robust-toral} to $\mathcal C$.

Denote by $Q$ the open set given by this lemma. With the notation
of the proof of Theorem~\ref{thm:toral-entropy} we have, for all
$y\in F_\omega$,
\[
 \ell_z(x+\sigma\lambda ty)=\ell_z(x)+tyv\bmod\mathbb Z^J.
\]
The image of $x+\sigma\lambda tF_\omega$ by $\ell_z$ is
therefore $\ell_z(x)+C_t(F_\omega,v)$, which intersects $Q$.
In particular, for \emph{any} $z$ the open set $G_z=\ell_z^{-1}(Q)$
intersects all the required copies, for all $\omega\in\Omega$.
Averaging in $z$ as before we can choose one for which
$m(G_z\cap[0,1])\le m_J(Q)\le\beta$.
\end{proof}

Note that we have already considered all the translations.
To obtain a set containing no affine copy of any member of a
family, it remains to consider the sign and the size of the
dilation. We record the argument since we shall use it twice.

\begin{lemma}[Reduction to dyadic scales]\label{lem:scalewise}
Let $\mathcal A$ be a family of nonempty bounded subsets of $\mathbb R$.
Suppose that for every $\gamma > 0$, $k \in \mathbb Z$ and
$\sigma \in \{-1,1\}$ there is an open set $G \subseteq \mathbb R$ with
$m(G \cap [0,1]) \le \gamma$ which intersects $x+\sigma2^ktA$ for all
$x \in \mathbb R$, all $1 \le t \le 2$ and all $A \in \mathcal A$. Then for
every $\varepsilon > 0$ there is a compact set $E \subseteq [0,1]$ with
$m(E) \ge 1-\varepsilon$ which contains no affine copy of any member of
$\mathcal A$.
\end{lemma}

\begin{proof}
Given $\varepsilon > 0$, for each pair $(k,\sigma)$ choose
$G_{k,\sigma}$ as in the hypothesis with
$\gamma = \varepsilon 2^{-|k|-3}$. Put
\[
 E = [0,1]\setminus\bigcup_{k \in \mathbb Z}
                            (G_{k,1} \cup G_{k,-1}).
\]
Then $E$ is compact and
\[
       1-m(E) \le \frac{\varepsilon}4
              \left(1+2\sum_{k = 1}^\infty 2^{-k}\right) < \varepsilon .
\]
If $x+tA \subseteq E$, $A \in \mathcal A$, $t \ne 0$, take
$k = \lfloor\log_2|t|\rfloor$ and $\sigma = t/|t|$. Since
$1 \le |t|/2^k < 2$, the set $G_{k,\sigma}$ intersects $x+tA$,
a contradiction.
\end{proof}

\subsection{Finite-parameter families of bi-Lipschitz images}

Suppose that we want a set containing no affine copy of
$f_\omega(V)$ for any $\omega$ in a bounded interval. For fixed $\omega$
we will need $O(1/r)$ configurations to cover the family obtained
by varying $t$. If $f_\omega$ depends in a Lipschitz way on
$\omega$, we can discretise $\omega$ at the same scale as $t$.
Thus $O(1/r^2)$ configurations suffice for a cover of the whole
family. In either case the logarithm of the covering number is
$O(\log(1/r))$, and the same holds for any fixed number of
parameters.

\begin{lemma}[Uniform critical covering]\label{lem:uniform-critical}
Let $I \subset \mathbb R$ be a compact interval, and let $V \subseteq I$
satisfy the critical covering condition (\ref{eq:critical-covering}).
Let $\Omega \subset \mathbb R^D$ be nonempty and compact, and let
$f_\omega:I \to \mathbb R$, $\omega \in \Omega$, be functions such that
$$
 c|x-y| \le |f_\omega(x)-f_\omega(y)| \le C|x-y|
$$
and
$$
 |f_\omega(x)-f_{\omega'}(x)| \le \Lambda|\omega-\omega'|
$$
for all $x,y \in I$ and $\omega,\omega' \in \Omega$, where $0 < c\le
C < \infty$ and $\Lambda < \infty$. Then for every $\varepsilon > 0$ there is
a compact set $E \subseteq [0,1]$ with $m(E) \ge 1-\varepsilon$ which
contains no affine copy of $f_\omega(V)$ for any $\omega \in \Omega$.
\end{lemma}

\begin{proof}
Write $\ell = |I| > 0$. We may assume $\Lambda \ge 0$. Let $r > 0$ be
small and let $F = \{y_1,\ldots,y_M\}$ be a maximal $r$-separated
subset of $V$. Then
\[
 N(V,r) \le M \le 1+\frac{\ell}{r},\qquad
 \begin{aligned}
   \operatorname{diam} f_\omega(F)&\le C\ell,\\
   \operatorname{gap} f_\omega(F)&\ge cr .
 \end{aligned}
\]
We can therefore repeat the argument of Remark~\ref{rem:recovery}
with $J = 1$ and $v = 1/(10C\ell)$ for all $\omega$. Indeed if
$y,y' \in F$ are distinct and $1 \le t \le 2$, then
\[
       \rho:=\frac{cr}{10C\ell}\le
       |t(f_\omega(y)-f_\omega(y'))v| \le \frac15 ,
\]
so $\rho(f_\omega(F),v) \ge \rho$.

Let us estimate the covering number at scale $\eta=\rho/1000$.
Since we multiply by $v$ in the definition of $C_t$, it suffices
to allow an error of
\[
            \frac{\eta}{v}=\frac{\rho}{1000v}=\frac{cr}{1000}
\]
in the numbers $tf_\omega(y_i)$. The question is how many
values of $(\omega,t)$ we need in order to achieve this for
\emph{all} $i$.

Let $S=\max_{(x,\omega)\in I\times\Omega}|f_\omega(x)|$, finite by compactness
and the two Lipschitz estimates. We have
\begin{align*}
 |tf_\omega(y_i)-t'f_{\omega'}(y_i)|
 &\le |t-t'|\,|f_\omega(y_i)|+t'|f_\omega(y_i)-f_{\omega'}(y_i)|\\
 &\le S|t-t'|+2\Lambda|\omega-\omega'|.
\end{align*}
Thus it suffices that $(\omega,t)$ and $(\omega',t')$ belong to
the same cube of diameter $cr/(1000(S+2\Lambda))$. Indeed, on
multiplying by $v$ and reducing modulo one we obtain
\[
     d_H(C_t(f_\omega(F),v),C_{t'}(f_{\omega'}(F),v))\le\eta .
\]
Notice that the side length is a fixed multiple of $r$,
independent of $M$. Since $\Omega\times[1,2]$ is bounded, we can
cover it by at most $(C_1/r)^{D+1}$ such cubes. Choose one parameter
from each nonempty intersection. By Corollary~\ref{cor:joint-families}
with $\lambda=2^k$ and $F_\omega=f_\omega(F)$, for every
$k\in\mathbb Z$ and $\sigma=\pm1$ we get an open set $G$ which
intersects
\[
       x+\sigma2^kt f_\omega(F)\subseteq x+\sigma2^kt f_\omega(V)
\]
for all $x\in\mathbb R$, $t\in[1,2]$ and $\omega\in\Omega$,
and satisfies
\[
 m(G\cap[0,1])\le\beta\le
 \frac{2(D+1)\log(C_1/r)+2\log(1+\ell/r)+1}{N(V,r)} .
\]
By \eqref{eq:critical-covering} the right hand side can be made
arbitrarily small by the choice of $r$. Hence the result by
Lemma~\ref{lem:scalewise}, since the sets $f_\omega(V)$ are
nonempty and bounded.
\end{proof}

\section{Additive and nonlinear configurations}\label{sec:applications}

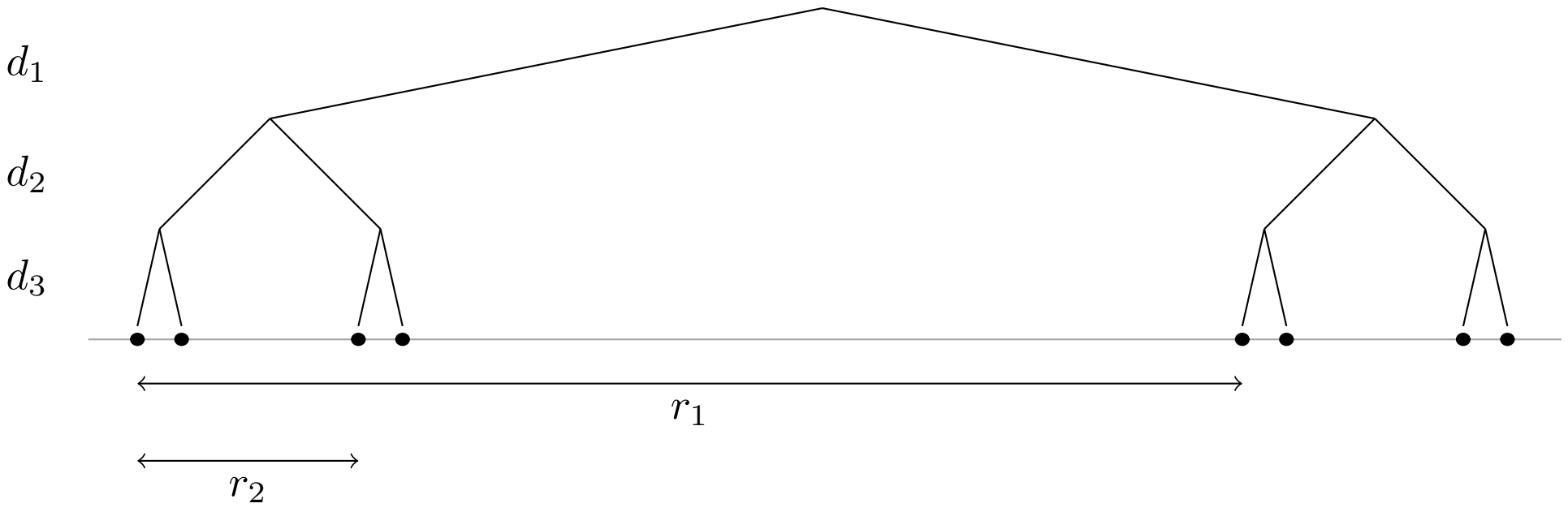
\begin{figure}[htbp]
\centering
\begin{tikzpicture}[font=\small,yscale=0.9]
 \draw[black!35] (-0.4,0)--(11.6,0);
 \foreach \a in {0,9} {
  \draw (5.58,3)--({\a+1.08},2);
  \foreach \b in {0,1.8} {
   \draw ({\a+1.08},2)--({\a+\b+0.18},1);
   \foreach \c in {0,0.36} {
    \draw ({\a+\b+0.18},1)--({\a+\b+\c},0.12);
\fill ({\a+\b+\c},0) circle (0.06); } } } \foreach \j/\y in
{1/2.5,2/1.5,3/0.56} \node at (-0.9,\y) {$d_\j$}; \draw[<->]
(0,-0.4)--(9,-0.4) node[midway,below] {$r_1$}; \draw[<->]
(0,-1.1)--(1.8,-1.1) node[midway,below] {$r_2$};
\end{tikzpicture}
\caption{The points $\sum_jd_jr_j$ with $d_j\in\{0,1\}$ and the tree
of their digit words, drawn schematically. Under
\eqref{eq:digit-tail}, two words first differing at position
$j$ give points about $|r_j|$ apart.}
\label{fig:digits}
\end{figure}

\subsection{Lacunary digit expansions}

We first consider sets of the form $\{\sum_j d_jr_j\}$, where
the $r_j$'s decrease rapidly in absolute value and the $d_j$'s
belong to a fixed finite set of real numbers. We need not take
all the words $(d_j)_j$. For instance, for the sum of three sets
we will only use words with three nonzero digits.

If two words first differ at the $j$th place, the corresponding
points are at distance comparable to $|r_j|$ (Figure~\ref{fig:digits}).
So we would like to divide by $r_j$. Since we do not know in
advance where the first difference will occur, we use one coordinate
for each possible $j$.

There are three numbers to keep track of. The words will have
length $J_n$, but we only need $m_n$ coordinates if there are
$m_n$ possible positions of a first difference. How many phases
will we need to record in all these coordinates together? The
same quotient may occur in different coordinates, as happened for
the powers of $\lambda$ in the introduction. We denote the number
of distinct quotients, with the digits taken into account, by $K_n$.

\begin{corollary}[Finite sets with lacunary digit expansions]
\label{cor:lacunary-digits}
Let $D \subseteq \mathbb R$ be a finite set with at least two elements,
and let $\delta_D$ and $\Delta_D$ denote the smallest and the largest
distance between two distinct elements of $D$. Suppose that a set
$X \subseteq \mathbb R$ contains finite sets of the form
\begin{equation}\label{eq:digit-form}
F_n = b_n+\left\{\sum_{j = 1}^{J_n}d_jr_{n,j}: (d_1,\dots,d_{J_n})\in
L_n\right\},
\end{equation}
where $J_n$ is a positive integer, $L_n\subseteq D^{J_n}$,
$b_n\in\mathbb R$, the numbers $r_{n,j}$ are nonzero, and
\begin{equation}\label{eq:digit-tail}
\sum_{\ell > j}|r_{n,\ell}| \le \frac{\delta_D}{100\Delta_D}|r_{n,j}|
\end{equation}
for all $1\le j<J_n$. Since we will assume that $\#L_n\to\infty$,
we discard finitely many initial terms if necessary so that
$\#L_n\ge2$ for all $n$. Fix a reference digit $d_*\in D$. Let $Q_n$ be the
set of positions at which two distinct words of $L_n$ first differ, let
$m_n = \#Q_n$, and let $s_n$ be the largest number of positions at which a
word of $L_n$ has a digit different from $d_*$. Let
\begin{equation}\label{eq:digit-ratio-complexity}
 \Lambda_n = \left\{\frac{(d_a-d_*)r_{n,a}}{r_{n,q}}:
 d \in L_n, 1\le a\le J_n, d_a \ne d_*, q \in Q_n\right\}
\end{equation}
and $K_n = \#\Lambda_n$. If
\begin{equation}\label{eq:digit-entropy}
 \#L_n \to \infty\text{ and }K_n\log(2+s_nm_n) = o(\#L_n),
\end{equation}
then $X$ is not measure universal. In particular, if $R_n$ denotes the
number of distinct ratios $\frac{r_{n,a}}{r_{n,q}}$ with
$1 \le a,q \le J_n$, then the condition
\begin{equation}\label{eq:digit-simple-ratio-condition}
 \#L_n \to \infty\text{ and }R_n\log(2+J_n) = o(\#L_n)
\end{equation}
is sufficient.
\end{corollary}

\begin{proof}
Fix $n$ and omit the subscript $n$.
For example, if $L=\{000,111\}$ and $d_*=0$, the word length is
$J=3$, but $Q=\{1\}$, so $m=1$. In the one coordinate we will
use to distinguish the points, all three digits of $111$ contribute
to the sum, i.e., $s=3$.

Suppose two words $d,d'$ first differ at $k$. Subtracting the
common initial part of the two sums and dividing by $r_k$ we get,
for the corresponding points $y,y'$,
\[
 \left|\frac{y-y'}{r_k}-(d_k-d'_k)\right|
 \le\Delta_D\sum_{\ell > k}\frac{|r_\ell|}{|r_k|}
 \le\frac{\delta_D}{100}
\]
by \eqref{eq:digit-tail}. In particular $y \ne y'$, since
$|d_k-d'_k| \ge \delta_D$, and $\#F = \#L$.

Keep $J=J_n$ for the length of the words. For the torus we need
only $m=\#Q$ coordinates, one for each possible first difference.
Take $v=(1/(10\Delta_Dr_q))_{q\in Q}\in\mathbb R^m$.
We included the factor
$10\Delta_D$ so that in the coordinate corresponding to $k$
there is no cancellation modulo one. Indeed, for $1 \le t \le 2$,
\[
       \frac{99\delta_D}{1000\Delta_D}
       \le |t(y-y')v_k| \le \frac{202}{1000} < \frac12 .
\]
Since $k \in Q$, we get
\begin{equation}\label{eq:digit-separation}
 \rho(F,v) \ge \rho_D,\text{ where }\rho_D = \frac{\delta_D}{20\Delta_D}.
\end{equation}
The same estimate remains valid if further coordinates are added to
$v$.

To count phases it is convenient to subtract the same digit $d_*$
everywhere. This changes all our points by the same translation.
More precisely, if $\gamma = b+d_*\sum_a r_a$ then
$$
 C_t(F,v) = t\gamma v+\left\{t\sum_a(d_a-d_*)r_av\bmod\mathbb Z^m:
 d \in L\right\}.
$$
How much information about $t$ do we need in order to recover
the set in braces? Given a word $d$ and $q \in Q$, we have to add
at most $s$ numbers of the form $t\lambda/(10\Delta_D)$ modulo one,
where $\lambda = (d_a-d_*)r_a/r_q \in \Lambda$. Thus it suffices to know
$$
 \Phi(t) = \left(\frac{t\lambda}{10\Delta_D}\bmod1\right)_{\lambda \in \Lambda}
 \in\mathbb T^K.
$$
There are two tori here. The points we want to separate lie
in $\mathbb T^m$. To estimate the covering number we cover the
phase vectors $\Phi(t)$ in $\mathbb T^K$. Fix $0<\eta\le1$. Since $\#L\ge2$ we
have $s,m\ge1$. Suppose that
$d_\infty(\Phi(t),\Phi(u))\le\eta/s$. For each word and each
coordinate $q\in Q$, the triangle inequality on the circle gives
an error at most $s(\eta/s)=\eta$ on adding the phases. Matching
equal words and translating $C_u(F,v)$ by $(t-u)\gamma v$ gives
$d_{\mathrm{sh}}(C_t(F,v),C_u(F,v))\le\eta$. Dividing
each circle into $\lceil s/\eta\rceil$ equal arcs, we cover
$\mathbb T^K$ by at most $(\frac{Cs}{\eta})^K$ cubes of diameter at
most $\frac{\eta}{s}$, and for each cube which contains a point
$\Phi(t)$ with $1 \le t \le 2$ we choose one such value of $t$. The
corresponding configurations form an internal cover at radius $\eta$,
and so
\begin{equation}\label{eq:digit-shape-entropy}
 \mathcal N_{\mathrm{sh}}(\{C_t(F,v):1 \le t \le 2\},\eta)
 \le\left(\frac{Cs}{\eta}\right)^K.
\end{equation}
This count depends on the number of phases, with no bound on the
sizes of the ratios in $\Lambda$. For
$\eta = \frac{\rho(F,v)}{1000m}$ the logarithm of the right side is
$O_D(K\log(2+sm))$, by (\ref{eq:digit-separation}). The hypothesis
(\ref{eq:digit-entropy}) therefore implies
(\ref{eq:toral-entropy-hypothesis}) with $M_n = \#L_n$, and the first
assertion follows from Theorem~\ref{thm:toral-entropy}. The second
assertion follows from the first, because $m \le J$, $s \le J$ and
$K \le (\#D)R$.
\end{proof}

Since $R_n \le J_n^2$, the condition
(\ref{eq:digit-simple-ratio-condition}) holds automatically for
families of words whose lengths $J_n$ tend to infinity and which satisfy
$$
 \liminf_{n \to \infty}\frac{\log\#L_n}{J_n} > 0.
$$

\subsection{Three summands}

\begin{corollary}[Bourgain's three-summand theorem]
\label{cor:Bourgain-triple}
If $A_1,A_2,A_3 \subseteq \mathbb R$ are infinite sets, then
$A_1+A_2+A_3$ is not measure universal.
\end{corollary}

\begin{proof}
If one of the $A_i$ is unbounded, so is their sum, and $[0,1]$
contains no affine copy of it. Otherwise, subtracting an accumulation
point from each $A_i$, we may suppose that all three accumulate
at zero. This only translates the sum.

For each $N\ge2$ we want $N^3$ sums, with at most $(3N)^2$
quotients to record. To make sure that the sums are distinct we
choose all $3N$ terms so that their absolute values form a
lacunary sequence. Take in order
\[
 r_1,\ldots,r_N \in A_1,\qquad
 r_{N+1},\ldots,r_{2N} \in A_2,\qquad
 r_{2N+1},\ldots,r_{3N} \in A_3,
\]
with $0<|r_{j+1}|\le 10^{-3}|r_j|$ for all $1\le j<3N$.
At each change of summand we
can still make the next term as small as we please. Since
$\sum_{\ell>j}|r_\ell|\le |r_j|/999$, \eqref{eq:digit-tail}
holds with $D=\{0,1\}$ and $\delta_D=\Delta_D=1$. Take $J=3N$.
Each of the $N^3$ words having a single $1$ in each of the three
groups gives one sum. Denote the set of these sums by
$F_N\subseteq A_1+A_2+A_3$. With $v_j=1/(10r_j)$, $1\le j\le J$,
the proof of Corollary~\ref{cor:lacunary-digits} gives
\begin{equation}\label{eq:Bourgain-separation}
\#F_N = N^3\text{ and }\rho(F_N,v) \ge \frac{1}{20}.
\end{equation}
Here we used \emph{all} $J$ coordinates, including those outside
the set $Q$ of possible first differences. So in the covering
argument we also let $q$ run through all of $\{1,\ldots,J\}$.
With $d_*=0$ each coordinate of a sum is obtained by adding just
three phases $tr_a/(10r_q)$ modulo one. There are at most $J^2$
phases to record. Approximating each to within $\eta/3$ as in
\eqref{eq:digit-shape-entropy} gives, for $0<\eta\le1$,
\begin{equation}\label{eq:Bourgain-shape-entropy}
\log\mathcal N_{\mathrm{sh}}(\{C_t(F_N,v):1 \le t \le 2\},\eta) \le
J^2\log\frac{C}{\eta}.
\end{equation}
For $\eta = \frac{\rho(F_N,v)}{1000J}$ and $J = 3N$ the right side is
$O(N^2\log N) = o(N^3)$, and we conclude by
Theorem~\ref{thm:toral-entropy}. This is Bourgain's entropy
argument written in terms of the ratios $r_i/r_j$. See also
\cite[Section~7]{TaoToolkit}.
\end{proof}

\begin{remark}\label{rem:covering-no-Bourgain}
Let $Q = \{0\} \cup \{e^{-2^n}:n \ge 1\}$. Only
$O(\log\log(1/r))$ of its points exceed $r$, and one interval
covers the rest. Hence $N(Q,r) = O(\log\log(1/r))$. Adding
three intervals of radius $r/3$ gives an interval of radius $r$,
so $N(Q+Q+Q,r)\le N(Q,r/3)^3$. In particular
$N(Q+Q+Q,r) = O((\log\log\frac{1}{r})^3)$, so Bourgain's theorem also
covers sums of upper logarithmic box dimension zero, which fail
(\ref{eq:critical-covering}).
\end{remark}

\subsection{Nonlinear images}

Suppose that instead of $x_1+x_2+x_3$ we have a function of
several variables. There are two facts about the sum which we
used in the preceding proof. When varying one of the summands
the change in the sum is exactly the change in that summand.
This allowed us to separate the sums by choosing the summands
at sufficiently different scales. Also, although we had $N^3$
sums, in each coordinate we only had to determine $3N$ phases.

For the first part it will suffice to assume that the function
is bi-Lipschitz in each variable separately, with uniform constants.
For the second part, consider for instance the term $x_1x_2$ in
a function of four variables. If we have $n$ choices of each
$x_i$, the same term occurs $n^2$ times for each fixed choice of
$x_1,x_2$, as we vary $x_3,x_4$. We only have to take its phase
into account once in each coordinate.

A similar observation for the monomials in the expansion of a
polynomial of a sum is used in the proof of
\cite[Proposition~4.3]{BurginGaoYip}, where the authors count
the possible collections of cubes of a grid intersecting a
configuration. They use interpolation for the separation of
points \cite[Lemmas~4.1 and~4.2]{BurginGaoYip}. We give the
argument for functions which can be written as a sum of terms
depending on few variables.

\begin{theorem}[Nonlinear images with low interaction order]\label{thm:low-interaction-nonlinear}
Let $q \ge 1$ and $r \ge q+2$ be integers, let $\delta_0 > 0$, and let $F$ be
a real-valued function on the cube $(-\delta_0,\delta_0)^r$. Suppose that
$F$ is uniformly bi-Lipschitz in each coordinate separately, in the
sense that there are constants $0 < c \le C < \infty$ such that
\begin{equation}\label{eq:separate-bilip}
 c|s-t| \le |F(x+se_i)-F(x+te_i)| \le C|s-t|
\end{equation}
whenever $1 \le i \le r$ and both $x+se_i$ and $x+te_i$ belong to the
cube, where $e_i$ is the $i$th coordinate vector. Suppose also that
$$
F(x) = \sum_{\nu = 1}^{L}G_\nu(x_{I_\nu}),
$$
where each $I_\nu \subseteq \{1,\dots,r\}$ has at most $q$ elements, the
$G_\nu$ are real-valued functions, and $x_I = (x_i)_{i \in I}$. Thus every
term of the sum involves at most $q$ of the variables, and we say that
$F$ has interaction order at most $q$. No differentiability is assumed.
If $A_1,\dots,A_r \subset \mathbb R$ are sets each of which has $0$ as an
accumulation point, then for every $0 < \delta \le \delta_0$ the set
$$
F((A_1 \cap (-\delta,\delta)) \times \dots \times (A_r \cap (-\delta,\delta)))
$$
is not measure universal, and the same is therefore true of every set
containing it.

The avoiding sets can be chosen uniformly over compact families. Let
$\Omega$ be a nonempty compact metric space and let $F_\omega$,
$\omega \in \Omega$, be functions on $(-\delta_0,\delta_0)^r$ which satisfy
(\ref{eq:separate-bilip}) with the same constants $c$ and $C$ and which
admit decompositions as above with the same $L$ and the same index sets
$I_\nu$. Suppose that $\omega \mapsto F_\omega$ is continuous in the
uniform norm. Then for every $0 < \delta \le \delta_0$ and every
$\varepsilon > 0$ there is a compact set $E \subseteq [0,1]$ with
$m(E) \ge 1-\varepsilon$ which contains no affine copy of
$$
F_\omega((A_1 \cap (-\delta,\delta)) \times \dots \times (A_r \cap (-\delta,\delta)))
$$
for any $\omega \in \Omega$.
\end{theorem}

\begin{proof}[Proof of Theorem~\ref{thm:low-interaction-nonlinear}]
It suffices to prove the second assertion, taking $\Omega$ to be
a singleton for the first one. Fix $0 < \delta \le \delta_0$. We are
free to choose the points in the different $A_i$'s at very
different scales. We will do this so that, when comparing two
values of $F_\omega$, the change due to one variable is larger
than twice the sum of the changes due to all the others. Put
$$
 \varepsilon_0 = \min\left\{\frac{1}{4},\frac{c}{8rC}\right\}.
$$

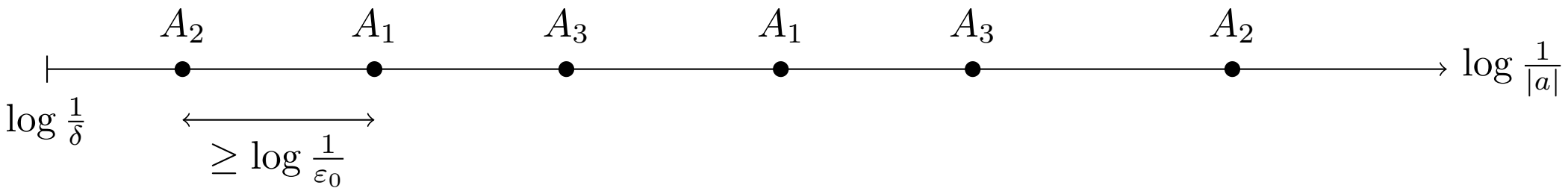
\begin{figure}[htbp]
\centering
\begin{tikzpicture}[font=\small]
 \draw[->] (0,0)--(12.4,0) node[right] {$\log\frac{1}{|a|}$};
 \draw (0,0.12)--(0,-0.12) node[below] {$\log\frac{1}{\delta}$};
 \foreach \x/\i in {1.2/2,2.9/1,4.6/3,6.5/1,8.2/3,10.5/2} {
  \fill (\x,0) circle (0.07);
  \node[above] at (\x,0.1) {$A_{\i}$};
 }
 \draw[<->] (1.2,-0.45)--(2.9,-0.45) node[midway,below]
  {$\ge\log\frac{1}{\varepsilon_0}$};
\end{tikzpicture}
\caption{The six points chosen for $r=3$ and $n=2$, represented
by $\log(1/|a|)$. Above each point we indicate the set $A_i$ from
which it was chosen.}
\label{fig:selected-points}
\end{figure}

For each $n\ge2$ choose $n$ nonzero points in each
$A_i\cap(-\delta,\delta)$, and denote the set of points chosen
in $A_i$ by $X_{n,i}$. We require that the $rn$ absolute values
be distinct and that, in decreasing order, each be at most
$\varepsilon_0$ times the preceding one (Figure~\ref{fig:selected-points}).
Since each $A_i$ accumulates at zero, we can choose the points
one at a time, starting with the largest absolute value. Put
$X_n=X_{n,1}\times\cdots\times X_{n,r}$. Thus $\#X_n=n^r$.

Fix $\omega \in \Omega$ and write $F = F_\omega$. If $a,b \in X_n$,
$a \ne b$, put
\[
       u = \max_{i:a_i \ne b_i}\max\{|a_i|,|b_i|\}.
\]
Interchanging $a$ and $b$ if necessary we can suppose that
$u = |a_{i_0}|$ for some $i_0$ with $a_{i_0} \ne b_{i_0}$.
Then $|b_{i_0}| \le \varepsilon_0 u$ and
$|a_i-b_i| \le 2\varepsilon_0u$ for $i \ne i_0$.

Replace $a_{i_0}$ by $b_{i_0}$, obtaining a point $a'$. By
\eqref{eq:separate-bilip},
\[
 c(1-\varepsilon_0)u \le |F(a)-F(a')| \le C(1+\varepsilon_0)u.
\]
Changing the remaining coordinates one at a time, still inside
$(-\delta,\delta)^r$, we get
\[
 |F(a')-F(b)| \le C\sum_{i \ne i_0}|a_i-b_i|
       \le 2(r-1)C\varepsilon_0 u \le cu/4.
\]
Since $\varepsilon_0 \le 1/4$ we have proved that
\begin{equation}\label{eq:low-interaction-dominant}
 \frac{c}{2}u \le |F(a)-F(b)| \le 2Cu.
\end{equation}
In particular $\#F_\omega(X_n)=n^r$. To each pair $a,b$ we
have associated a number $u$ such that the distance between
the images is comparable to $u$. Note that we made the choice
of $u$ using only $a$ and $b$. In particular it is the same
for all $\omega$. There are $rn$ possible absolute values of
the points chosen in the $A_i$'s. Take $J=rn$ and, for each
of these values $u$, take the coordinate
\[
                      v_u=\frac{1}{20Cu}.
\]
By \eqref{eq:low-interaction-dominant}, using the $u$ corresponding
to $a,b$, we have
\[
 \frac{c}{40C}\le |tF_\omega(a)v_u-tF_\omega(b)v_u|\le\frac15
 \quad\text{for all }t\in[1,2].
\]
Since $1/5<1/2$ this distance is preserved on passing to the
circle. Therefore $\rho(F_\omega(X_n),v)\ge c/(40C)$ for all
$\omega\in\Omega$.

It remains to estimate the covering number. If we were to
specify the position of each point in each coordinate we would
have to give $rn^{r+1}$ numbers modulo one. Up to now we have
not used the hypothesis on the number of variables in each
term of the decomposition
\[
             F_\omega(a)=\sum_{\nu=1}^L G_{\nu,\omega}(a_{I_\nu}).
\]
For a fixed coordinate $u$ and a fixed $\nu$, the number
\[
                  tv_uG_{\nu,\omega}(a_{I_\nu})\bmod1
\]
is the same for all $a\in X_n$ with prescribed coordinates in
$I_\nu$. Hence there are only $n^{|I_\nu|}\le n^q$ phases to
specify. Denote by $\Phi(\omega,t)$ the vector of these phases
for all $u,\nu$ and all choices of $a_{I_\nu}$. The indices
$(u,\nu,a_{I_\nu})$ are independent of $\omega,t$, and
$\Phi(\omega,t)\in\mathbb T^K$, where
\[
             K=J\sum_{\nu=1}^L n^{|I_\nu|}\le rL n^{q+1}.
\]
If $d_\infty(\Phi(\omega,t),\Phi(\omega',t'))\le\eta/L$, then,
for all $a\in X_n$, we have
\[
 d_\infty(tF_\omega(a)v,t'F_{\omega'}(a)v)\le\eta,
\]
since in each coordinate we are adding $L$ phases, and we use
the same $L$ indices for both parameters.
Let $0<\eta\le1$. We can cover $\mathbb T^K$ by at most
$(C'L/\eta)^K$ cubes of diameter at most $\eta/L$, where $C'$
is an absolute constant. In each cube containing some
$\Phi(\omega,t)$ choose one such $(\omega,t)$. The corresponding
configurations give an internal cover of radius $\eta$. In
particular, for $\eta=c/(40000CJ)$, the covering number $H_n$
satisfies
\[
 \log H_n\le K\log\frac{C'L}{\eta}
          =O(n^{q+1}\log n)=o(n^r),
\]
where in the last two steps we have used that $J=rn$ and
$r\ge q+2$, respectively.

Note that we have made no assumption on the dependence of
$G_{\nu,\omega}$ on $\omega$. In fact, to choose one point in
each of the above cubes which intersects the image of $\Phi$,
we do not need this image to be compact. The continuity needed
to apply Corollary~\ref{cor:joint-families} is that of the
functions $\omega\mapsto F_\omega(a)$ for all $a\in X_n$.

Let $Y=\prod_{i=1}^r(A_i\cap(-\delta,\delta))$. We apply
Lemma~\ref{lem:scalewise} to the family $\{F_\omega(Y):\omega\in\Omega\}$.
Each set is nonempty and bounded, since, changing one coordinate
at a time, we have $|F_\omega(x)-F_\omega(0)|\le Cr\delta$ for all
$x\in Y$. Given $\gamma>0$ choose $n$ such that
\[
                    \frac{2\log(H_n n^r)+1}{n^r}<\gamma.
\]
For each $k\in\mathbb Z$ and $\sigma=\pm1$,
Corollary~\ref{cor:joint-families} with $\lambda=2^k$, $M=n^r$
and $\rho=c/(40C)$ gives an open set $G$ with $m(G\cap[0,1])<\gamma$
intersecting
\[
 x+\sigma 2^ktF_\omega(X_n)\subseteq x+\sigma 2^ktF_\omega(Y)
\]
for all $x\in\mathbb R$, $t\in[1,2]$ and $\omega\in\Omega$.
This proves the hypothesis of the lemma. The same conclusion
holds for supersets, since an affine copy of a superset contains
an affine copy of the original set.
\end{proof}

For $q = 1$ and $r = 3$, the function $F(x) = x_1+x_2+x_3$ recovers
Corollary~\ref{cor:Bourgain-triple}, after the same reduction to
sets accumulating at zero. For $q=2$ we may have terms depending
on two variables, even if all the $A_i$ are superlacunary.
For instance, if $0<\theta<1$, the function
$$
 F(x) = x_1+x_2+x_3+x_4+\theta|x_1+x_2|+\theta|x_3+x_4|
$$
has interaction order two. Changing any one variable by $h$
changes the linear part by $h$ and the remaining part by at
most $\theta|h|$ in absolute value. Hence \eqref{eq:separate-bilip}
holds with $c=1-\theta$ and $C=1+\theta$, although $F$ is not
differentiable everywhere.

\begin{corollary}[A product of two sums]\label{cor:low-interaction-examples}
If $A_1,A_2,A_3,A_4\subseteq\mathbb R$ all accumulate at zero, then
$(1+A_1+A_2)(1+A_3+A_4)$ is not measure universal.
\end{corollary}

\begin{proof}
Expanding the product gives
\[
 (1+x_1+x_2)(1+x_3+x_4)
  =1+\sum_{i=1}^4 x_i+\sum_{i=1}^2\sum_{j=3}^4 x_ix_j.
\]
Each term involves at most two variables. On $(-1/4,1/4)^4$,
changing one variable by $h$ changes the product by $h$ times
the other factor, which lies between $1/2$ and $3/2$. Thus
\eqref{eq:separate-bilip} holds with $c=1/2$ and $C=3/2$.
Apply Theorem~\ref{thm:low-interaction-nonlinear} with $q=2$
and $r=4$ to the restrictions of the $A_i$ to $(-1/4,1/4)$.
\end{proof}

\subsection{Lacunary sequences and finite geometric progressions}

Suppose that $S,T$ contain positive lacunary sequences, that is,
sequences $(b_j)$ with $b_{j+1}\le\lambda b_j$ for some fixed
$0<\lambda<1$. Write $I_1(W),I_2(W)$ for the numbers of terms
of the two sequences in $[e^{-W},\infty)$. If
\[
 \limsup_{W\to\infty}\frac{I_1(W)I_2(W)}{W}=\infty,
\]
neither $S+T$ nor $S-T$ is measure universal by
\cite[Theorem~1]{MoraIosevichKulkarniRojasYavicoli}. Under the
same hypothesis Burgin, Gao and Yip
\cite[Theorem~3.4]{BurginGaoYip} obtain a single compact subset
of $[0,1]$ of measure arbitrarily close to one containing neither
$P(S+T)$ nor $P(S-T)$ for any nonconstant real polynomial $P$.

What happens when the common ratio of a finite geometric
progression decreases? For $\lambda,\ldots,\lambda^J$ the
logarithmic span $(J-1)\log(1/\lambda)$ can be arbitrarily large
even for fixed $J\ge2$. Yet the quotients $\lambda^i/\lambda^j$,
$1\le i,j\le J$, take exactly $2J-1$ values, independently of
$\lambda$ (Figure~\ref{fig:synchronized-ratios}). This observation
gives the following result for affine copies.

\begin{corollary}[Subsets of finite geometric progressions]
\label{cor:geometric-progressions}
Let $S,T \subseteq \mathbb R$. Suppose that for each $n$ there are
an integer $J_n\ge2$, disjoint nonempty sets
$I_n,I'_n\subseteq\{1,\dots,J_n\}$ and numbers
$x_n,y_n \in \mathbb R$, $c_n \ne 0$ and $0 < \lambda_n \le \frac{1}{201}$ such
that
$$
 x_n+c_n\{\lambda_n^j:j \in I_n\} \subseteq S
$$
and
$$
 y_n+c_n\{\lambda_n^j:j \in I'_n\} \subseteq T.
$$
Let $p_n = \#I_n$ and $q_n = \#I'_n$. If
\begin{equation}\label{eq:geometric-progressions}
J_n\log(2+J_n) = o(p_nq_n),
\end{equation}
then neither $S+T$ nor $S-T$ is measure universal. The ratios
$\lambda_n$ may tend to zero arbitrarily fast. In particular, if
a set $S$ contains affine images of finite geometric progressions
of the form
$$
 x_n+c_n\{\lambda_n,\lambda_n^2,\dots,\lambda_n^{J_n}\}
$$
with $x_n \in \mathbb R$, $c_n \ne 0$, $0 < \lambda_n \le \frac{1}{201}$ and
$J_n \to \infty$, then neither $S+S$ nor $S-S$ is measure universal.
\end{corollary}

\begin{proof}
We apply Corollary~\ref{cor:lacunary-digits} with $r_{n,j} = c_n\lambda_n^j$.
Indeed, for $(i,j) \in I_n \times I'_n$ we have
\[
       x_n\pm y_n+r_{n,i}\pm r_{n,j} \in S\pm T.
\]
Thus $b_n = x_n\pm y_n$ and we use the words which have a $1$ at
$i$, a $\pm1$ at $j$ and zeros elsewhere. Since $I_n$ and $I'_n$
are disjoint these give $p_nq_n$ distinct words, and
$p_nq_n \to \infty$ by \eqref{eq:geometric-progressions}.
We take $D = \{0,1\}$ for the sum and $D = \{-1,0,1\}$ for the
difference. As $\lambda_n \le 1/201$,
$$
 \sum_{\ell > j}|r_{n,\ell}| \le \frac{\lambda_n}{1-\lambda_n}|r_{n,j}|
 \le\frac{1}{200}|r_{n,j}|,
$$
which gives \eqref{eq:digit-tail} since
$\delta_D/(100\Delta_D)$ is $1/100$ and $1/200$, respectively.

Take $d_*=0$. Clearly $s_n = 2$ and $m_n \le J_n$. The advantage
of the common ratio is that in \eqref{eq:digit-ratio-complexity}
we only get numbers of the form
\[
       \pm\lambda_n^{a-q},\qquad \text{where }-(J_n-1) \le a-q \le J_n-1.
\]
Hence $K_n \le 2(2J_n-1) < 4J_n$ and
\eqref{eq:geometric-progressions} gives
\eqref{eq:digit-entropy}. This proves the first assertion.

For the second take $T = S$, $y_n = x_n$ and split $\{1,\dots,J_n\}$
into two parts as equal as possible. Then
$p_nq_n \ge (J_n^2-1)/4$, so \eqref{eq:geometric-progressions}
holds as $J_n \to \infty$.
\end{proof}

\begin{figure}[htbp]
\centering
\begin{tikzpicture}[font=\small]
 \node[align=center] at (2.1,4.3)
      {Sums $\lambda^i+\lambda^j$};
 \node[align=center] at (8.25,4.3)
      {Exponents $i-j$};
 \fill[black!6] (0,0.6) rectangle (4.2,3);
 \foreach \i in {0,1,2,3} {
   \draw[black!45] ({1.4*\i},0.6)--({1.4*\i},3);
   \draw[black!45] (0,{0.6+0.8*\i})--(4.2,{0.6+0.8*\i});
 }
 \foreach \i in {1,2,3} {
   \node[anchor=east] at (-0.12,{3.4-0.8*\i}) {$i=\i$};
   \foreach \j in {4,5,6} {
     \node[font=\footnotesize] at ({1.4*(\j-3.5)},{3.4-0.8*\i})
          {$\lambda^{\i}+\lambda^{\j}$};
   }
 }
 \foreach \j in {4,5,6} {
   \node at ({1.4*(\j-3.5)},3.35) {$j=\j$};
 }
 \foreach \i in {1,2,3,4,5,6} {
   \fill[black!18] ({6.6+0.55*(\i-1)},{3.6-0.55*\i})
        rectangle ++(0.55,0.55);
 }
 \foreach \i in {1,2,3,4,5} {
   \fill[black!8] ({6.6+0.55*\i},{3.6-0.55*\i})
        rectangle ++(0.55,0.55);
 }
 \foreach \i in {0,1,2,3,4,5,6} {
   \draw[black!45] ({6.6+0.55*\i},0.3)--({6.6+0.55*\i},3.6);
   \draw[black!45] (6.6,{0.3+0.55*\i})--(9.9,{0.3+0.55*\i});
 }
 \foreach \i in {1,2,3,4,5,6} {
   \node[font=\footnotesize] at (6.35,{3.875-0.55*\i}) {$\i$};
   \node[font=\footnotesize] at ({6.325+0.55*\i},3.82) {$\i$};
   \foreach \j in {1,2,3,4,5,6} {
     \node[font=\footnotesize] at
          ({6.325+0.55*\j},{3.875-0.55*\i})
          {$\the\numexpr\i-\j\relax$};
   }
 }
 \node at (6.05,1.95) {$i$};
 \node[align=center] at (2.1,-0.15)
      {$m^2=9$ distinct sums};
 \node[align=center] at (8.25,-0.15)
      {$4m-1=11$ distinct ratios};
\end{tikzpicture}
\caption{For $0<\lambda\le1/201$ the $m^2$ sums
$\lambda^i+\lambda^j$ with $1\le i\le m<j\le2m$ are distinct.
The quotients $\lambda^i/\lambda^j$ with $1\le i,j\le2m$ take
$4m-1$ values. Thus the first number grows quadratically in $m$
and the second linearly. Here $m=3$. The left table gives the
nine sums and the right one the eleven possible exponents $i-j$,
constant on each diagonal. The two shaded diagonals correspond
to $i-j=0$ and $i-j=-1$. The entries are arranged by
their indices, so their positions in the table do not represent
their distances on the line.}
\label{fig:synchronized-ratios}
\end{figure}

\subsection{Comparison with earlier criteria}
\label{subsec:strict-twofold-example}

In this subsection $d_{\mathbb T}$ denotes the distance on the circle
$\mathbb T = \mathbb R/\mathbb Z$, which is the case $J = 1$ of the metric
$d_\infty$.

\begin{lemma}[A covering obstruction to uniform dilation density]
\label{lem:sublog-no-density}
Let $K \subseteq \mathbb R$ be nonempty and compact, and suppose that
$$
 \liminf_{r\downarrow0}\frac{N(K,r)}{\log\frac{1}{r}} < \frac{1}{2\log 32}.
$$
Then there are arbitrarily large real numbers $\tau > 0$ such that
$d_{\mathbb T}(\tau x,0) \le \frac{1}{16}$ for every $x \in K$. In
particular, $K$ does not satisfy the uniform large-dilation density
hypothesis of \cite[Proposition~3.2]{RajchmanCompanion}.
\end{lemma}

\begin{proof}
Fix $T \ge 1$. We want to find a suitable $\tau \ge T$, which we
will take of the form $qT$ with $q$ a positive integer. If we
approximate the centres of $M$ intervals simultaneously, the
pigeonhole principle gives us a $q$ at most $Q^M$ for an error
of $1/Q$. We must also keep $qTr$ small.

Take $Q = 32$. By hypothesis, for arbitrarily small $r > 0$ we have,
with $M = N(K,r)$,
\[
           M\log Q \le \frac12\log\frac1r,\quad\text{i.e.}\quad
                           Q^M \le r^{-1/2}.
\]
Choose such an $r$ with $T\sqrt r < 1/Q$.

\begin{figure}[htbp]
\centering
\begin{tikzpicture}[scale=4.2]
 \fill[black!12] (0.25,0.25) rectangle (0.5,0.5);
 \draw[step=0.25,black!40] (0,0) grid (1,1);
 \foreach \k in {0,...,16}
  \fill ({mod(0.421*\k,1)},{mod(0.355*\k,1)}) circle (0.01);
\end{tikzpicture}
\caption{The pigeonhole step for $M=2$, with $Q=4$ instead of $32$ and
$(Tc_1,Tc_2)\equiv(0.421,0.355)$. The two points in the shaded square
are those with $k=1$ and $k=15$, so $q=14$ and $qTc_j$ is within $\frac14$ of $\mathbb Z$.}
\label{fig:pigeonhole}
\end{figure}
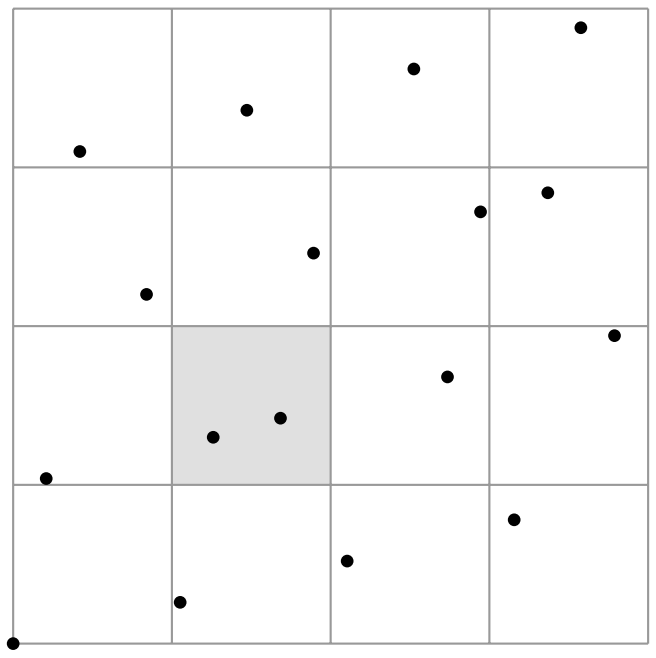

Cover $K$ by closed
intervals of radius $r$ with centers $c_1,\dots,c_M$, and divide
$\mathbb T^M$ into $Q^M$ cubes of side $\frac{1}{Q}$. Among the $Q^M+1$
points $k(Tc_1,\dots,Tc_M)\bmod\mathbb Z^M$ with $0 \le k \le Q^M$, two
lie
in the same cube (Figure~\ref{fig:pigeonhole}), and the
difference of their indices is an integer $1 \le q \le Q^M$ such that
$d_{\mathbb T}(qTc_j,0) \le \frac{1}{Q}$ for every $j$. Let $\tau = qT$, so
that $T \le \tau \le TQ^M \le \frac{T}{\sqrt r}$. If $x \in K$ and
$|x-c_j| \le r$, then
$$
 d_{\mathbb T}(\tau x,0) \le \frac{1}{Q}+\tau r
 \le\frac{1}{Q}+T\sqrt r < \frac{2}{Q} = \frac{1}{16}.
$$
Since $T$ was arbitrary, the numbers $\tau$ obtained in this way are
unbounded. For each of them, the set $\tau K\bmod1$ stays at distance
at least $\frac{7}{16}$ from the point $\frac{1}{2}$ of $\mathbb T$, so
it is not true that $\tau K\bmod1$ is $\delta$-dense for all large
$\tau$ when $\delta < \frac{7}{16}$.
\end{proof}

How do we choose the progressions? We want the number of distinct
quotients of their terms to grow only linearly with their length.
At the same time we want few points in any given interval on the
logarithmic scale. Taking negative logarithms turns a geometric
progression into an arithmetic progression. We can make its common
difference as large as we please by taking the common ratio small.
We will also leave a gap between successive arithmetic progressions
much larger than the diameter of the preceding one.

\begin{figure}[tbp]
\centering
\begin{tikzpicture}
 \draw[->] (0,0)--(11,0) node[right] {$\lambda$};
 \foreach \m/\s/\k in {4/0.3/0.15,5/3/0.2,6/7.5/0.25} {
  \foreach \r in {1,...,\m} {
   \fill ({\s+\r*\k},0) circle (0.05);
   \draw[fill=white] ({\s+(\r+\m)*\k},0) circle (0.05);
  }
  \node[above] at ({\s+\m*\k},0.1) {$m=\m$};
 }
\end{tikzpicture}
\caption{The arithmetic progressions $\Lambda_4,\Lambda_5,\Lambda_6$,
drawn schematically. Filled and open dots represent $-\log x$ for
$x\in U$ and $x\in V$, respectively. The common difference in
$\Lambda_m$ is $\kappa_m$. The gap after $\Lambda_m$ grows faster
than its diameter.}
\label{fig:exponents}
\end{figure}
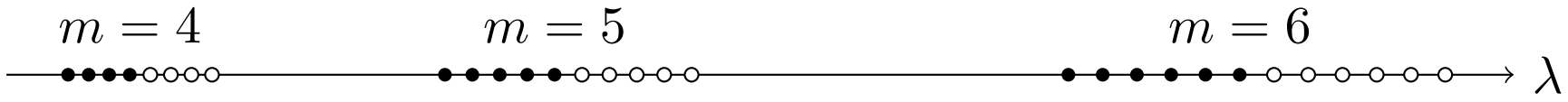

For $m\ge4$ take $\kappa_m=2^{m^3}$ and $L_m=2^{m^6}$, and put
$q_m=e^{-\kappa_m}$ and $c_m=e^{-L_m}$. Define
$$
 U = \{0\} \cup \bigcup_{m \ge 4}\{c_mq_m^r:1 \le r \le m\}
$$
and
$$
 V = \{0\} \cup \bigcup_{m \ge 4}\{c_mq_m^r:m+1 \le r \le 2m\}.
$$
Thus $-\log x$ runs through the set
$$
 \Lambda=\bigcup_{m\ge4}\Lambda_m,\qquad
 \Lambda_m=\{L_m+r\kappa_m:1\le r\le2m\},
$$
as $x$ runs through the positive elements of $U\cup V$. In each
arithmetic progression $\Lambda_m$, the first $m$ terms correspond
to points of $U$ and the last $m$ to points of $V$
(Figure~\ref{fig:exponents}). Recall that
we call $U$ and $V$ superlacunary if in each set the ratios of
consecutive positive elements, listed in decreasing order, tend
to zero.

\begin{theorem}[A two-fold sumset outside earlier criteria]
\label{thm:strict-twofold-example}
The sets $U$ and $V$ are compact and superlacunary, and for each
$\sigma \in \{-1,1\}$ the compact set $U+\sigma V$ is not measure
universal. Moreover, the following estimates hold with an absolute
constant $C$.
\begin{enumerate}
\item For $T \ge 1$,
\begin{equation}\label{eq:strict-twofold-profile}
 \Pi_{U+\sigma V}(T) \le C(1+\log(2+T))^{\frac{2}{3}} = o(T),
\end{equation}
so no sequence of finite subsets of $U+\sigma V$ satisfies the
finite-spacing criterion.
\item As $r\downarrow0$,
\begin{equation}\label{eq:strict-twofold-covering}
 N(U+\sigma V,r)
 \le C\left(1+\log\left(2+\log\frac{1}{r}\right)\right)^{\frac{2}{3}}
 =o\left(\log\frac{1}{r}\right),
\end{equation}
so $U+\sigma V$ does not satisfy the critical covering condition, and
it does not have the uniform large-dilation density used in
\cite{RajchmanCompanion}.
\item For $S \in \mathbb R$ and $W \ge 1$, let $P(S,W)$ and $Q(S,W)$ be the
numbers of positive elements of $U$ and of $V$, respectively, in the
interval $[e^{-(S+W)},e^{-S}]$. Then
\begin{equation}\label{eq:strict-twofold-counting}
 P(S,W)+Q(S,W) \le C(1+\log(2+W))^{\frac{1}{3}}
\end{equation}
uniformly in $S$, and consequently
\begin{equation}\label{eq:strict-twofold-local-span}
 \sup_{S \in \mathbb R}\frac{P(S,W)Q(S,W)}{W}
 \le\frac{C(1+\log(2+W))^{\frac{2}{3}}}{W} \to 0
\end{equation}
as $W \to \infty$. In particular, there is no sequence of pairs of finite
sets $U' \subset U\setminus\{0\}$ and $V' \subset V\setminus\{0\}$, with
both cardinalities tending to infinity, such that
$\log\frac{\max(U' \cup V')}{\min(U' \cup V')} = o(\#U'\#V')$, and the
counting criterion of
\cite[Theorem~1]{MoraIosevichKulkarniRojasYavicoli} does not apply with
summands contained in $U$ and $V$.
\end{enumerate}
Finally, both $U+V$ and $U-V$ are countable. Neither supports a
Rajchman probability measure, and every set of full measure in
$\mathbb R$ contains an affine copy of each of them.
\end{theorem}

\begin{proof}
Consider first the positive elements of $U\cup V$ in decreasing
order. The quotients of consecutive terms within the $m$th
geometric progression are $q_m=e^{-\kappa_m}$. For the last
term of one progression and the first of the next one the
quotient is
\[
 \frac{c_{m+1}q_{m+1}}{c_mq_m^{2m}}
 =\exp\bigl(-(L_{m+1}+\kappa_{m+1}-L_m-2m\kappa_m)\bigr).
\]
Both quotients tend to zero. This remains true on passing to
subsequences, so $U$ and $V$ are superlacunary. Their only
accumulation point is zero, which belongs to both of them.
Thus $U$ and $V$ are compact and so is $U+\sigma V$, being
the continuous image of $U\times V$ by $(u,v)\mapsto u+\sigma v$.

To see that $U+\sigma V$ is not measure universal, apply
Corollary~\ref{cor:geometric-progressions} with $S=U$, $T=V$,
$J_m=2m$, $I_m=\{1,\ldots,m\}$ and $I'_m=\{m+1,\ldots,2m\}$.
Indeed, $q_m\le1/201$ and $2m\log(2+2m)=o(m^2)$.

We prove (3) first. Since $e^{-\lambda}\in[e^{-(S+W)},e^{-S}]$
if and only if $\lambda\in[S,S+W]$, and $U\cap V=\{0\}$, we have
\[
        P(S,W)+Q(S,W)=\#(\Lambda\cap[S,S+W]).
\]
Thus we have to estimate, for all $T\ge1$,
$$
 M_\Lambda(T) = \sup_{s \in \mathbb R}\#(\Lambda \cap [s,s+T]).
$$
We claim that
\begin{equation}\label{eq:strict-twofold-window-count}
 M_\Lambda(T) \le C(1+\log(2+T))^{\frac{1}{3}}.
\end{equation}
Fix an interval $I$ of length $T$. We first count \emph{all}
the points in the progressions $\Lambda_m$ for which $L_m\le2T$,
whether or not they belong to $I$. There are at most
\[
 \sum_{m\le(\log_2(2T))^{1/6}}2m\le C(1+\log(2+T))^{1/3}
\]
such points, by the choice of $L_m$.

Of the remaining progressions at most one can intersect $I$.
Indeed, $2m\kappa_m\le L_m$ and $4L_m<L_{m+1}$ for all $m\ge4$,
since $m^6-m^3\ge\log_2(2m)$ and $(m+1)^6-m^6>2$. Hence, if
$L_{m+1}>2T$,
\[
 \min\Lambda_{m+1}-\max\Lambda_m
 >L_{m+1}-L_m-2m\kappa_m>\tfrac12 L_{m+1}>T.
\]
Suppose $I$ intersects one such $\Lambda_m$. If $\kappa_m>T$,
we add at most one point. Otherwise
$2^{m^3}=\kappa_m\le T$, so we add at most
$2m\le2(\log_2 T)^{1/3}$ points. This proves
\eqref{eq:strict-twofold-window-count}.

Taking $T=W$ gives \eqref{eq:strict-twofold-counting}, and
$4P(S,W)Q(S,W)\le(P(S,W)+Q(S,W))^2$ gives
\eqref{eq:strict-twofold-local-span}. To see the consequence for
finite subsets, take nonempty finite sets $U'\subset U\setminus\{0\}$
and $V'\subset V\setminus\{0\}$. Put
\[
 S=-\log\max(U'\cup V'),\qquad
 W=\log\frac{\max(U'\cup V')}{\min(U'\cup V')}.
\]
Then $U'\cup V'\subseteq[e^{-(S+W)},e^{-S}]$. Consecutive
elements of $\Lambda$ differ by at least $\kappa_4$, so
$W\ge(\#U'+\#V'-1)\kappa_4$. In particular $W\to\infty$ if
both cardinalities tend to infinity. By
\eqref{eq:strict-twofold-local-span},
\[
       \frac{\#U'\#V'}{W}\le\frac{P(S,W)Q(S,W)}{W}\to0,
\]
which rules out the condition in (3). Also, as $U,V\subseteq[0,1]$,
for any two lacunary sequences contained in $U,V$ respectively we
have $I_1(W)\le P(0,W)$ and $I_2(W)\le Q(0,W)$. Hence
$I_1(W)I_2(W)/W\to0$ and we cannot apply
\cite[Theorem~1]{MoraIosevichKulkarniRojasYavicoli}.

We turn to (1). We have counted the points of $U$ and $V$ in
intervals on the logarithmic scale. What does this tell us
about the distances between points of $U+\sigma V$?

Let $W_0=U\cup V$. The argument works for the larger set
$W_0+\sigma W_0$, since all that we will use is that a sum or
difference involves at most two terms. Write
\[
                   x=\sum_{\lambda\in\Lambda}a_\lambda(x)e^{-\lambda}.
\]
Combining equal terms, we have $\sum_\lambda|a_\lambda(x)|\le2$.
The coefficients belong to $\{0,1,2\}$ if $\sigma=1$ and to
$\{-1,0,1\}$ if $\sigma=-1$.

Take two different coefficient vectors, giving points $x,y$,
and let $\lambda$ be the first index at which the vectors differ.
The term of index $\lambda$ in $x-y$ has absolute value
$e^{-\lambda}$ or $2e^{-\lambda}$. For the remaining terms,
\[
 \sum_{\mu>\lambda}|a_\mu(x)-a_\mu(y)|
 \le \sum_{\mu\in\Lambda}(|a_\mu(x)|+|a_\mu(y)|)\le4.
\]
Since $\mu\ge\lambda+\kappa_4$ for all $\mu\in\Lambda$ with
$\mu>\lambda$, the remaining terms contribute at most
$4e^{-\kappa_4}e^{-\lambda}<e^{-\lambda}/3$ in absolute value.
It follows that
\begin{equation}\label{eq:strict-twofold-leading}
 C_0^{-1}e^{-\lambda} \le |x-y| \le C_0e^{-\lambda}
\end{equation}
with $C_0=3$. In particular $x\ne y$, which also proves the
uniqueness of the coefficient vector.

Let $E\subseteq W_0+\sigma W_0$ be finite with at least two points,
$D=\operatorname{diam}E$ and $\delta=\operatorname{gap}E$. For
any two distinct $x,y\in E$ we have $\delta\le|x-y|\le D$.
Consequently, by \eqref{eq:strict-twofold-leading}, the first
index $\lambda$ at which their coefficients differ satisfies
\[
 C_0^{-1}e^{-\lambda}\le D,\qquad \delta\le C_0e^{-\lambda},
\]
or equivalently
\[
        \log\frac1D-\log C_0\le\lambda\le
        \log\frac1\delta+\log C_0.
\]
Denote this interval by $I$. Below $\min I$ all the coefficient
vectors agree. We can also discard all the indices above $\max I$,
since we still distinguish any two points using their first
different coefficient. Note that the length of $I$ is
$\log(D/\delta)+C_1$, where $C_1=2\log C_0$. The position of
$I$ depends on $D$, which explains why we needed a bound uniform
over all intervals of the same length.

There are $k=\#(\Lambda\cap I)\le M_\Lambda(\log(D/\delta)+C_1)$
indices left. We can choose at most two of them to have nonzero
coefficients, with at most two choices for each nonzero coefficient.
Thus there are at most $1+2k+4\binom k2$ possibilities. We obtain
$$
 \#E \le C\left(1+M_\Lambda\left(\log\frac{D}{\delta}+C_1\right)\right)^2.
$$

By (\ref{eq:strict-twofold-window-count}) this gives
(\ref{eq:strict-twofold-profile}), and the claim about finite spacing
follows from the remarks after
Lemma~\ref{lem:local-log-profile-comparison}.

For (\ref{eq:strict-twofold-covering}), let
$D_0=\operatorname{diam}(U+\sigma V)$ and take $0<r<D_0/e$.
Let $F$ be a maximal $r$-separated subset of $U+\sigma V$. Since
$2r<D_0$, one interval of radius $r$ cannot cover $U+\sigma V$.
Thus $\#F\ge N(U+\sigma V,r)\ge2$, whereas
$\log\frac{\operatorname{diam}F}{\operatorname{gap}F} \le \log\frac{D_0}{r}$
and therefore $\#F \le \Pi_{U+\sigma V}(\log\frac{D_0}{r})$. Thus
(\ref{eq:strict-twofold-profile}) implies
(\ref{eq:strict-twofold-covering}). By
(\ref{eq:strict-twofold-covering}) and Lemma~\ref{lem:sublog-no-density}, the compact set $U+\sigma V$ does not have
uniform large-dilation density.

Finally, $U+\sigma V$ is countable. A Rajchman measure has no atoms
(see \cite{LyonsRajchman}). Indeed, if $\mu$ is such a probability
measure and $a\in\mathbb R$, then
\[
 \frac1{2T}\int_{-T}^T e^{2\pi i a\xi}\widehat\mu(\xi)\,d\xi
 =\int_{\mathbb R}\frac{\sin(2\pi T(x-a))}{2\pi T(x-a)}\,d\mu(x),
\]
where the integrand on the right equals one at $a$. The left hand
side tends to zero by Fourier decay and the right hand side tends
to $\mu(\{a\})$ by dominated convergence. Thus no Rajchman
probability measure is supported on $U+\sigma V$. As observed
in the introduction, every set of full measure in $\mathbb R$
contains a translate of every countable subset of $\mathbb R$.
\end{proof}

\begin{remark}[Comparison with Burgin, Gao and Yip]\label{rem:twofold-comparison}
We have seen that $I_1(W)I_2(W)/W\to0$ for every choice
of lacunary sequences in $U$ and $V$. Thus the counting
hypothesis of \cite[Theorem~3.4]{BurginGaoYip} fails for
these particular summands. But to prove that $K=U+\sigma V$
is not measure universal it suffices to find \emph{any} subset
of $K$ which is not measure universal. Could we apply their
results to some other sum, or to its image by a polynomial?

Consider first \cite[Theorem~1.3]{BurginGaoYip}. In both parts
of that theorem one needs finite sets $B_n\subset(0,\infty)$
with $\max B_n\to0$, $\#B_n\to\infty$ and
\[
 \log\frac{\operatorname{diam}B_n}{\operatorname{gap}B_n}
          =o(\#B_n).
\]
By \eqref{eq:strict-twofold-profile} we cannot have
$B_n\subseteq K$ for infinitely many $n$. We claim that the
same is true of $f(B_n)$ for any fixed nonconstant real analytic
function $f$ on an open interval containing zero.

If $f'(0)\ne0$, this is immediate since $f$ is bi-Lipschitz
near zero. If $f'(0)=0$, the gaps may decrease considerably.
We need to take into account how much the diameter decreases
as well.
Let $h\ge1$ be the order of the first nonconstant term of $f$
at zero. For all sufficiently small $t>0$, $f'(t)$ has constant
sign and $|f'(t)|\asymp_f t^{h-1}$. Integrating from $x$ to $y$
and factoring $y^h-x^h$, we get
\[
 |f(y)-f(x)|\asymp_f y^h-x^h
   =(y-x)\sum_{\ell=0}^{h-1}x^\ell y^{h-1-\ell}
   \asymp_h(y-x)y^{h-1}
\]
for all sufficiently small $0<x<y$. Write
$a=\min B_n$, $b=\max B_n$, $D=b-a$ and
$g=\operatorname{gap}B_n$. For all sufficiently large $n$,
$f$ is strictly monotone on $[a,b]$. Taking $x=a$ and $y=b$
gives the diameter of the image up to a constant. To estimate
the smallest gap from below, observe that for \emph{every} pair
$x,y\in B_n$ with $x<y$ we have $y-x\ge g$ and $y\ge a+g$.
Consequently
\[
 \frac{\operatorname{diam} f(B_n)}{\operatorname{gap} f(B_n)}
 \lesssim_f \frac{Db^{h-1}}{g(a+g)^{h-1}}
 \le \left(\frac{D}{g}\right)^h,
\]
where in the last inequality we used
$(a+D)/(a+g)\le D/g$ since $D\ge g$. Taking logarithms
and using $\#f(B_n)=\#B_n$ proves the claim, again by
\eqref{eq:strict-twofold-profile}.

Now let $T$ be \emph{any} signed sum satisfying the counting
hypothesis of \cite[Theorem~3.4]{BurginGaoYip}. In the proof on
p.~15, after passing to a subsequence, the authors find
a fixed sign $\tau$ and finite sets $B_n\subset(0,\infty)$
such that $\tau B_n\subseteq T$, $\max B_n\to0$ and
\[
      \#B_n\ge c nW_n,\qquad
      \operatorname{gap}B_n\ge\frac23 e^{-W_n},
\]
where $W_n\to\infty$ and $c>0$ is independent of $n$. Since
$\operatorname{diam}B_n\le1$ eventually, we get
\[
  \frac1{\#B_n}\log\frac{\operatorname{diam}B_n}{\operatorname{gap}B_n}
  \le\frac{W_n+\log(3/2)}{c n W_n}\longrightarrow0
                   \quad\text{as }n\to\infty.
\]
If for some sufficiently small $\delta>0$ we had
\[
        f(t)\in K\quad\text{for all }t\in T
                               \text{ with }0<|t|<\delta,
\]
we would have $f(\tau B_n)\subseteq K$ for all large $n$.
Applying the claim to $t\mapsto f(\tau t)$ rules this out.

For sums of three arbitrary infinite sets we have no such gap
hypothesis to use. Instead, we count accumulation points twice.
We show that $K$ contains no $P(A+B+C)$ for infinite sets $A,B,C$
and a nonconstant polynomial $P$. This deals with
\cite[Theorem~1.5]{BurginGaoYip}, since we may fix one element
of each further summand and translate the argument of $P$.
Write $\operatorname{acc}(X)$ for the set of accumulation points
of $X$. We claim that
\[
 \operatorname{acc}(K)\subseteq U\cup\sigma V,\qquad
 \operatorname{acc}(\operatorname{acc}(K))\subseteq\{0\}.
\]
Indeed, take a convergent sequence of distinct sums $u_n+\sigma v_n$.
By compactness we may pass to a subsequence for which $u_n\to u\in U$
and $v_n\to v\in V$. If both $u$ and $v$ were nonzero, they would
be isolated, so the sums would eventually be constant. This gives
the first inclusion. The second follows since zero is the only
accumulation point of $U\cup\sigma V$.

Suppose now that $P(A+B+C)\subseteq K$. Fixing two of the
summands at a time, we see that all three sets are bounded, since
$|P(t)|\to\infty$ as $|t|\to\infty$. Take accumulation points $a$
of $A$ and $b$ of $B$. Fix $y\in B$ and $z\in C$. As distinct
points $x\in A$ tend to $a$, the values $P(x+y+z)$ tend to
$P(a+y+z)$ and take infinitely many distinct values, since each
value of $P$ has only finitely many preimages. Thus
$P(a+B+C)\subseteq\operatorname{acc}(K)$. Letting $y$ tend to
$b$ in the same way gives
$P(a+b+C)\subseteq\operatorname{acc}(\operatorname{acc}(K))$.
This is impossible since $P(a+b+C)$ is infinite.
\end{remark}

\section{Local covering growth of pseudofunction supports}\label{sec:pseudofunction}

In Lemma~\ref{lem:sublog-no-density} we used small covering
numbers along a sequence of scales to find arbitrarily large
$\tau$ for which $\tau K$ modulo one is disjoint from a fixed interval.
What happens if
$K$ supports a nonzero finite measure whose Fourier transform tends to zero at
infinity? We will see that $\tau K$ modulo one must intersect any given
open interval once $|\tau|$ is large enough. In fact the argument
works for distributions and we will apply it to small pieces of $K$.

\subsection{Localization and large dilates}

Let us recall that a finite Borel measure $\nu$ on $\mathbb R$
is a Rajchman measure if
\[
 \widehat\nu(\xi) = \int_{\mathbb R}e^{-2\pi i\xi x}\,d\nu(x)
 \longrightarrow 0\qquad\text{as }|\xi| \to \infty
\]
(see \cite{Bremont,LyonsRajchman}). Suppose we are interested
in a relatively open subset of $\operatorname{supp}\nu$, say
$O\cap\operatorname{supp}\nu\ne\varnothing$, where $O$ is open.
If we restrict $\nu$ to $O$, its support need not be contained
in $O$. We can instead take $\varphi\in C_c^\infty(O)$ such that
$\int\varphi\,d\nu\ne0$. For a positive measure $\nu$ it suffices
to take $\varphi$ nonnegative and strictly positive at a point
of $O\cap\operatorname{supp}\nu$. As
\[
                \widehat{\varphi\nu}=\widehat\varphi*\widehat\nu
\]
and $\widehat\varphi\in L^1(\mathbb R)$, $\varphi\nu$ is again
a Rajchman measure, now supported in $O\cap\operatorname{supp}\nu$.
We shall use the same argument for distributions.

A distribution $S$ on $\mathbb R$ is a continuous linear
functional on the space $C_c^\infty(\mathbb R)$ of smooth functions
of compact support. We will use continuity in the following form.
If $\psi_n,\psi$ have their supports in a fixed compact set and
$\psi_n^{(j)}\to\psi^{(j)}$ uniformly for each $j\ge0$, then
$\langle S,\psi_n\rangle\to\langle S,\psi\rangle$. We write
$\langle\varphi S,\psi\rangle = \langle S,\varphi\psi\rangle$ for
$\varphi$ smooth. Recall that
\[
 O \cap \operatorname{supp}S = \varnothing
 \quad\Longleftrightarrow\quad
 \langle S,\psi\rangle = 0\quad\text{for all }\psi \in C_c^\infty(O).
\]
If $S \in \mathcal E'(\mathbb R)$, i.e., $S$ has compact support, we
put $\langle S,g\rangle = \langle S,\chi g\rangle$ for $g$ smooth,
where $\chi \in C_c^\infty(\mathbb R)$ is identically one near
$\operatorname{supp}S$. Two choices of cutoff give the same
answer since their difference vanishes near $\operatorname{supp}S$.
After multiplying by $\chi$ we see that we may pass a limit under
the pairing if the smooth functions and each of their derivatives
converge uniformly on compact sets. We use this below for Fourier
inversion and for Fourier series. Taking $g(x)=e^{-2\pi i\xi x}$
we get
\[
             \widehat S(\xi) = \langle S,e^{-2\pi i\xi(\cdot)}\rangle .
\]
We say that $S$ is a \emph{pseudofunction} if
$\widehat S \in C_0(\mathbb R)$, i.e., $\widehat S$ is continuous
and tends to zero at infinity. In particular, every compactly
supported Rajchman measure is a pseudofunction.

\begin{lemma}[Localization of pseudofunctions]\label{lem:pf-localization}
Let $S$ be a nonzero compactly supported pseudofunction on
$\mathbb R$, and put $K = \operatorname{supp}S$. Every nonempty
relatively open subset of $K$ contains the support of a nonzero
compactly supported pseudofunction. Moreover, $K$ is perfect.
\end{lemma}

\begin{proof}
Let $V=K\cap O$ be nonempty, where $O$ is open. Since
$O\cap\operatorname{supp}S\ne\varnothing$, we can take a test
function $\varphi$ supported in $O$ with $\langle S,\varphi\rangle\ne0$.
Consider the distribution $T=\varphi S$, i.e.,
$$\langle T,\psi\rangle=\langle S,\varphi\psi\rangle.$$
We have
\[
  \operatorname{supp} T\subseteq K\cap\operatorname{supp}\varphi
      \subseteq V,\qquad \widehat T(0)=\langle S,\varphi\rangle\ne0.
\]
In particular $T$ is nonzero. To see that it is a pseudofunction,
write
\begin{align*}
  \widehat T(\xi)
  &=\langle S,\varphi(\cdot)e^{-2\pi i\xi(\cdot)}\rangle\\
  &=\left\langle S,\int_{\mathbb R}\widehat\varphi(u)
                           e^{-2\pi i(\xi-u)(\cdot)}\,du\right\rangle\\
  &=\int_{\mathbb R}\widehat\varphi(u)\widehat S(\xi-u)\,du .
\end{align*}
For the second equality we used Fourier inversion. To justify the
last equality, fix $\xi$ and consider the integral in the second
line as a function of $x$. After $j$ differentiations with respect
to $x$, the integrand has absolute value
\[
                 (2\pi|\xi-u|)^j\,|\widehat\varphi(u)|,
\]
which is integrable in $u$ for all $j\ge0$. Thus, multiplying by
the function $\chi$ above, we can pass the integral through the
pairing. Since $\widehat S$ is continuous and tends to zero at
infinity, the same holds for $\widehat T$, by dominated convergence
with majorant $\|\widehat S\|_\infty|\widehat\varphi|$.

For the last assertion suppose $p$ were an isolated point of
$K$. Then we could take $V=\{p\}$ and obtain a nonzero
pseudofunction supported on $\{p\}$. By the next lemma, whose
proof is independent of this one, the singleton $\{\tau p\bmod1\}$
would be $1/8$-dense in the circle for all sufficiently large
$\tau$. But its distance from $\tau p+1/2\bmod1$ is $1/2$.
\end{proof}
Recall that a set $E \subseteq \mathbb T$ is $\delta$-dense if
for every $z \in \mathbb T$ there exists $x \in E$ with
$d_{\mathbb T}(z,x) \le \delta$. We use the distance on the circle
as in Section~\ref{subsec:strict-twofold-example}.
\begin{lemma}[Pseudofunctions and large dilates]\label{lem:density}
Let $S \in \mathcal E'(\mathbb R)$ be a nonzero pseudofunction with
support $K$. Then for every $\delta > 0$ there is $L_\delta$ such that
$\tau K\bmod1$ is $\delta$-dense in $\mathbb T$ whenever
$|\tau| \ge L_\delta$.
\end{lemma}

\begin{proof}
Suppose first that $S$ is a probability measure. We may take
$0<\delta<1/8$. Let $h$ be a nonnegative smooth function on
$\mathbb T$ with support contained in $(-\delta,\delta)$ and
$\int_{\mathbb T}h=1$. We would like to prove that
\[
 \int h(y+\tau x)\,dS(x)\longrightarrow1
          \quad\text{as }|\tau|\to\infty
\]
uniformly in $y$. Indeed, the integral is zero if the translate
$y+\tau K$ modulo one is disjoint from the support of $h$.
By taking $y=-z$ for all $z\in\mathbb T$, uniform convergence
would give the same lower bound on $|\tau|$ for all the arcs
of radius $\delta$.

For a distribution we can replace the integral by
$\langle S,h(y+\tau(\cdot))\rangle$. Again the pairing vanishes
if the two sets are disjoint, since then the function vanishes
on a neighbourhood of $K$. There is, however, a small difficulty.
The constant term of the Fourier series of $h$ contributes
$\widehat S(0)$, which may be zero. We can change $S$ without
changing its support. Take $\varphi\in C_c^\infty(\mathbb R)$
with $\langle S,\varphi\rangle\ne0$. By Fourier inversion
\[
      0\ne\langle S,\varphi\rangle
        =\int_{\mathbb R}\widehat\varphi(u)\widehat S(-u)\,du,
\]
since the integral representing $\varphi$ converges with all
its derivatives uniformly on compact sets. Hence there exists
$\eta$ with $\widehat S(\eta)\ne0$. Put
\[
      T=\frac{e^{-2\pi i\eta(\cdot)}}{\widehat S(\eta)}S,\qquad
      \widehat T(\xi)=\frac{\widehat S(\xi+\eta)}{\widehat S(\eta)}.
\]
Then $T$ is still a pseudofunction, $\widehat T(0)=1$ and
$\operatorname{supp}T=K$ since the multiplier has a smooth
reciprocal.

Writing $\widehat h(k)=\int_0^1h(u)e^{-2\pi iku}\,du$, we get
\begin{align*}
 g_\tau(y):=\langle T,h(y+\tau(\cdot))\rangle
  &=\sum_{k\in\mathbb Z}\widehat h(k)e^{2\pi iky}\widehat T(-k\tau)\\
  &=1+\sum_{k\ne0}\widehat h(k)e^{2\pi iky}\widehat T(-k\tau).
\end{align*}
For each fixed $\tau$, the rapid decay of $\widehat h(k)$ gives
uniform convergence of the series for $h(y+\tau x)$ and all its
derivatives in $x$. This justifies pairing term by term. To
estimate the resulting sum, note that $|k\tau|\ge|\tau|$ for
all nonzero integers $k$. Since $\widehat T$ vanishes at infinity
and $\sum_k|\widehat h(k)|<\infty$, we obtain
\[
 \sup_y |g_\tau(y)-1|\le
 \sum_{k\ne0}|\widehat h(k)|\,\sup_{|\xi|\ge|\tau|}|\widehat T(\xi)|
               \longrightarrow0\qquad\text{as }|\tau|\to\infty.
\]
\begin{figure}[htbp]
\centering
\begin{tikzpicture}[font=\small]
 \draw (0,0) circle (1.6);
 \draw[line width=3pt,black!40] (-25:1.6) arc (-25:25:1.6);
 \node[right] at (0:1.75) {$0$};
 \node[right] at (25:1.7) {$\delta$};
 \node[right] at (-25:1.7) {$-\delta$};
 \foreach \t in {12,70,95,160,200,250,300}
  \fill (\t:1.6) circle (0.06);
\end{tikzpicture}
\caption{The circle $\mathbb T$, the arc $(-\delta,\delta)$
containing the support of $h$ (shaded), and a few points of
$y+\tau K\bmod1$ (dots). For $|\tau|\ge L_\delta$ the set intersects the arc.}
\label{fig:dilates}
\end{figure}
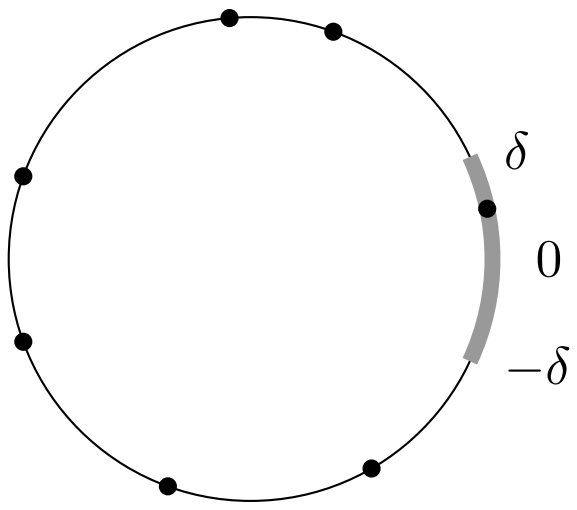
Choose $L_\delta$ so that the last bound is less than $1/2$
for $|\tau|\ge L_\delta$. Given $z\in\mathbb T$, take $y=-z$.
Since $g_\tau(-z)\ne0$, there is an $x\in K$ with
$-z+\tau x\bmod1\in(-\delta,\delta)$ (Figure~\ref{fig:dilates}).
Thus $d_{\mathbb T}(\tau x,z)<\delta$, as desired.
\end{proof}

\subsection{Amplification and the local covering theorem}\label{sec:rajchman}

The estimate we will get from Lemma~\ref{lem:sublog-no-density}
has the constant $1/(2\log32)$. To get, say, twice this constant
on $U$, we apply the estimate in two pieces of $U$ at positive
distance from each other. We can do this with as many pieces as
we wish.

\begin{lemma}[Amplification of local covering growth]\label{lem:local-covering}
Let $K \subseteq \mathbb R$ be nonempty and compact. Suppose that there is
a constant $c > 0$ such that
$$
 \liminf_{r\downarrow0}\frac{N(V,r)}{\log\frac{1}{r}} \ge c
$$
for every nonempty relatively open subset $V$ of $K$. Then for every
nonempty relatively open subset $U$ of $K$,
$$
 \lim_{r\downarrow0}\frac{N(U,r)}{\log\frac{1}{r}} = \infty.
$$
\end{lemma}

\begin{proof}
Fix $p \in \mathbb N$. Since $N(U,r) \to \infty$ we can take
$x_1 < \ldots < x_p$ in $U$. Choose $\delta > 0$ such that
\begin{align*}
 [x_j-2\delta,x_j+2\delta]\cap K &\subseteq U
      &&\text{for all }1\le j\le p,\\
 4\delta &< x_{j+1}-x_j
      &&\text{for all }1\le j<p.
\end{align*}
Put $V_j = K \cap (x_j-\delta,x_j+\delta)$. Any cover of $U$ by
intervals of radius $r < \delta$ gives $p$ covers, one of each
$V_j$, with no interval used twice. Thus
\[
 \frac{N(U,r)}{\log(1/r)}
 \ge\sum_{j = 1}^p\frac{N(V_j,r)}{\log(1/r)}\qquad
 \text{for all }0<r<\min\{\delta,1\}.
\]
Taking lower limits gives
\[
 \liminf_{r\downarrow0}\frac{N(U,r)}{\log(1/r)}
 \ge\sum_{j = 1}^p\liminf_{r\downarrow0}\frac{N(V_j,r)}{\log(1/r)}
 \ge pc .
\]
Here we chose $\delta$ after fixing $p$, whereas $c$ was fixed
at the outset. Letting $p \to \infty$ finishes the proof.
\end{proof}

\begin{proposition}[Local covering growth of pseudofunction supports]\label{prop:rajchman}
Let $S$ be a nonzero compactly supported pseudofunction on $\mathbb R$
and let $K = \operatorname{supp}S$. For every nonempty relatively open
subset $U$ of $K$,
\begin{equation}\label{eq:rajchman-full-limit}
\lim_{r\downarrow0}\frac{N(U,r)}{\log\frac{1}{r}} = \infty.
\end{equation}
\end{proposition}

\begin{proof}
Fix a nonempty relatively open subset $V$ of $K$. By
Lemma~\ref{lem:pf-localization} we can take a nonzero compactly
supported pseudofunction $T$ with $F = \operatorname{supp}T \subseteq V$.
Apply Lemma~\ref{lem:density} with $\delta = 1/8$ and $z = 1/2$.
For each sufficiently large $\tau > 0$ there is an $x \in F$ with
\[
 d_{\mathbb T}(\tau x,0)
 \ge\frac12-d_{\mathbb T}\left(\tau x,\frac12\right) \ge \frac38.
\]
In particular we cannot have $d_{\mathbb T}(\tau x,0) \le 1/16$
for all $x \in F$ for arbitrarily large $\tau$. Hence by
Lemma~\ref{lem:sublog-no-density},
\[
 \liminf_{r\downarrow0}\frac{N(V,r)}{\log(1/r)}
 \ge\liminf_{r\downarrow0}\frac{N(F,r)}{\log(1/r)}
 \ge\frac{1}{2\log32}.
\]
How large $\tau$ has to be may depend on $F$. The last constant
is the same for every $V$, so (\ref{eq:rajchman-full-limit})
follows from Lemma~\ref{lem:local-covering}.
\end{proof}

\begin{remark}[The critical logarithmic scale]\label{rem:rajchman-endpoint}
Taking $U = K$ in (\ref{eq:rajchman-full-limit}), we see that
$N(K,r)$ exceeds $\log(1/r)$ by a factor tending to infinity.
In particular, a compact set satisfying
$N(K,r) = O(\log(1/r))$ supports no nonzero pseudofunction.
The Cantor set in Remark~\ref{rem:endpoint} has this covering order.
Nevertheless, the support of a nonzero Rajchman measure can be
compact and have upper logarithmic box dimension $1$, as shown
in \cite[Theorem~5.5]{RajchmanCompanion}.
\end{remark}

\appendix
\section{Examples separating the criteria}\label{sec:structural-examples}

In Remark~\ref{rem:recovery} we saw how to obtain the hypotheses
of Theorem~\ref{thm:toral-entropy} from the finite sets of
Theorem~\ref{thm:kolountzakis}. Does the converse hold if we
assume the toral entropy condition on every nonempty relatively
open subset? We will give examples
of perfect compact sets $K$ for which we can apply the toral
criterion to $K\cap(x-r,x+r)$ for all $x\in K$ and $r>0$,
whereas we cannot apply the finite-spacing criterion even to
$K$ itself. For the nonuniversality of $K$ one can of course
use the theorem of Yavicoli quoted in the introduction.

To see why we have to consider arbitrary finite subsets of $K$,
let us start with a simple observation. Let $n\ge2$
and take $w_1,\ldots,w_{n-1}>0$ with all their subsums distinct.
Write $F_{n-1}$ for the set of these subsums, including $0$.
Taking $0<w_n<\operatorname{gap}F_{n-1}$ we get
\[
 F_n=F_{n-1}\cup(w_n+F_{n-1})
    =\left\{\sum_{j=1}^n\epsilon_jw_j:
             \epsilon_j\in\{0,1\}\text{ for all }1\le j\le n\right\}.
\]
We have $2^n$ points in pairs at distance $w_n$. We can make
$\operatorname{diam}F_n/\operatorname{gap}F_n$ as large as
we please, since it is at least $\operatorname{diam}F_{n-1}/w_n$.
This tells us very little about the same quotient for subsets
of $F_n$. For instance, by taking the smaller point of each
pair we get back $F_{n-1}$, independently of how small we took
$w_n$.

It is convenient to put
\[
 \Gamma(F)=\frac{\#F}{\log\left(2+
           \frac{\operatorname{diam}F}{\operatorname{gap}F}\right)}
\]
for all finite sets $F\subset\mathbb R$ with $\#F\ge2$. We have
added $2$ so as to include the case of two points, for which the
diameter equals the gap. We will bound $\Gamma(F)$ uniformly
over \emph{all} such subsets of $K$. Indeed, the finite-spacing
hypothesis is equivalent to $\sup_{F\subseteq K}\Gamma(F)=\infty$,
with the supremum taken over these sets. To see this, write
$D=\operatorname{diam}F$ and $g=\operatorname{gap}F$. Since $D/g\ge1$,
\[
  0\le\frac{1}{\Gamma(F)}-\frac{\log(D/g)}{\#F}
        \le\frac{\log3}{\#F}.
\]
Thus along the sequence of Theorem~\ref{thm:kolountzakis} we
have $\Gamma(F_j)\to\infty$. Conversely,
$\Gamma(F)\le\#F/\log3$, so that $\Gamma(F_j)\to\infty$ implies
$\#F_j\to\infty$ and the displayed inequality gives
$\log(\operatorname{diam}F_j/\operatorname{gap}F_j)/\#F_j\to0$.

We will first construct two Cantor sets. For one of them
$N(K,r)=o(\log(1/r))$ and for the other $N(K,r)\asymp\log(1/r)$
as $r\downarrow0$. In particular, both have Hausdorff dimension
zero, since $r^s\log(1/r)\to0$ as $r\downarrow0$ for all $s>0$.
To distinguish between them we use logarithmic dimensions.
Let us recall the definitions.

For $s>0$ let $h_s(0)=0$ and $h_s(r)=(\log(1/r))^{-s}$ for
all sufficiently small $r>0$. In the definition of Hausdorff
measure replace the $s$-th power of the diameter by $h_s$ of the
diameter. That is, take
\[
 \mathcal H^{h_s}_\delta(E)=
 \inf\left\{\sum_i h_s(\operatorname{diam}U_i):
       E\subseteq\bigcup_i U_i,\ \operatorname{diam}U_i\le\delta
       \text{ for all }i\right\},
\]
where the covers are countable, and put
$\mathcal H^{h_s}(E)=\lim_{\delta\downarrow0}\mathcal H^{h_s}_\delta(E)$.

For packing measure we use the radius of the balls. Given
$E\subseteq\mathbb R$, let $P^s_\delta(E)$ be the supremum of
$\sum_i h_s(r_i)$ over families of pairwise disjoint closed balls
with centers in $E$ and radii $0<r_i\le\delta$. Put
\[
 P^s_0(E)=\lim_{\delta\downarrow0}P^s_\delta(E),\qquad
 \mathcal P^{h_s}(E)=
   \inf\left\{\sum_i P^s_0(E_i):E=\bigcup_i E_i\right\},
\]
where again we take countable covers. Thus
\[
 \dim_H^{\log}K=\inf\{s>0:\mathcal H^{h_s}(K)=0\},\qquad
 \dim_P^{\log}K=\inf\{s>0:\mathcal P^{h_s}(K)=0\}.
\]
We claim that for every nonempty bounded set $K\subseteq\mathbb R$,
\begin{equation}\label{eq:chain}
 \dim_H^{\log}K \le \dim_P^{\log}K
 \le\overline{\dim}_{\mathrm B}^{\log}K.
\end{equation}
In fact, let $E\subseteq K$ and take a maximal family of disjoint
closed balls of radius $\delta$ with centers in $E$. There are
only finitely many, say $l$, since $E$ is bounded. Doubling their
radii we obtain a cover of $E$, since a point outside this cover
would be the center of another ball we could add to the family.
The new balls have diameter $4\delta$. Hence
\[
  \mathcal H^{h_s}_{4\delta}(E)\le l h_s(4\delta)
       \le 2^s l h_s(\delta)\le 2^s P^s_\delta(E)
\]
for $\delta$ small enough, since
$\log(1/(4\delta))\ge\frac12\log(1/\delta)$ for all
$0<\delta\le1/16$. Letting $\delta\downarrow0$ gives
$\mathcal H^{h_s}(E)\le2^sP^s_0(E)$. We need the inequality
with $\mathcal P^{h_s}$, which could be smaller than $P^s_0$.
For any countable cover $K=\bigcup_i E_i$ we have
\[
 \mathcal H^{h_s}(K)\le\sum_i\mathcal H^{h_s}(E_i)
                      \le2^s\sum_iP^s_0(E_i).
\]
Taking the infimum over the covers gives
$\mathcal H^{h_s}(K)\le2^s\mathcal P^{h_s}(K)$, proving the
first inequality of \eqref{eq:chain}.

To prove the other inequality take
$s>u>\overline{\dim}_{\mathrm B}^{\log}K$. Then
$N(K,r)\le(\log(1/r))^u$ for all sufficiently small $r$.
Given a packing with centers in $K$, we would like to use this
estimate to bound the number of balls with comparable values of $h_s(r_i)$.
For this purpose group the radii according to
\[
          2^k\le\log(1/r_i)<2^{k+1}.
\]
Each ball in this family contributes at most $2^{-ks}$ to the
sum. Also $r_i>e^{-2^{k+1}}$, so the distances between the
centers are greater than $2e^{-2^{k+1}}$. An interval of radius
$e^{-2^{k+1}}$ can therefore contain at most one center. Thus
for all sufficiently large $k$ the number of balls in the family
is at most $N(K,e^{-2^{k+1}})\le 2^{(k+1)u}$. It follows that
\[
 \sum_{r_i \le e^{-2^m}} h_s(r_i)
 \le \sum_{k \ge m}2^{(k+1)u}2^{-ks}
 = 2^u\sum_{k \ge m}2^{-k(s-u)}\longrightarrow0
\]
as $m\to\infty$, uniformly over packings with centers in $K$.
Thus $P^s_0(K)=0$, giving zero packing measure by taking $K$
itself as a cover.

We describe what the two Cantor sets have in common. Given a
sequence of positive numbers $(u_n)_{n\ge1}$ such that
$u_{n+1}\le u_n/8$ for all $n\ge1$, put
\[
 K(u)=\left\{\sum_{j=1}^\infty\epsilon_ju_j:
               \epsilon_j\in\{0,1\}\text{ for all }j\ge1\right\},
 \qquad R_n=\sum_{j>n}u_j
\]
for all $n\ge0$. We have $u_{n+1}\le R_n\le 2u_{n+1}$ and in
particular $R_n\le u_n/4$ for all $n\ge1$. If two sums differ
for the first time in the $k$th digit, their distance is between
$u_k-R_k$ and $u_k+R_k$. In particular, each point of $K(u)$ has
a unique expansion. By uniform convergence the map taking the
sequence of digits to the sum is continuous. Thus it is a
homeomorphism of the compact space $\{0,1\}^{\mathbb N}$ onto
$K(u)$, so $K(u)$ is compact and perfect.

Fixing the first $n$ digits we get a \emph{cylinder} of level
$n$. Its convex hull is $[c,c+R_n]$, where $c$ is the partial
sum, since we can take all the subsequent digits equal to $0$
or all equal to $1$. For instance, if we have fixed $n-1$ digits
with partial sum $c$, on choosing the $n$th digit we replace
$[c,c+R_{n-1}]$ by the two disjoint intervals
\[
 [c,c+R_n]\quad\text{and}\quad
 [c+u_n,c+u_n+R_n]=[c+u_n,c+R_{n-1}].
\]
Hence $R_0^{-1}K(u)$ is the symmetric Cantor set obtained by
starting with $[0,1]$ and keeping at step $n$ the two closed
intervals of length $R_n/R_0$ at the ends of each of the
preceding intervals.

There are two different counts we will need. To estimate the
covering number of $K(u)$ take $n\ge2$ and $u_{n+1}\le r<u_n$.
There are $2^n$ cylinders of level $n$, each of diameter
$R_n\le2u_{n+1}\le2r$. So an interval of radius $r$ suffices
for each of them. On the other hand, an interval of this radius
can intersect at most one cylinder of level $n-1$. In fact,
points in two different such cylinders differ for the first
time at some position $k\le n-1$ and are at distance at least
\[
             u_k-R_k\ge\frac34 u_{n-1}>2u_n>2r.
\]
Since every cylinder is nonempty, this proves
\[
       2^{n-1}\le N(K(u),r)\le 2^n
       \quad\text{for all }u_{n+1}\le r<u_n,\ n\ge2.
\]

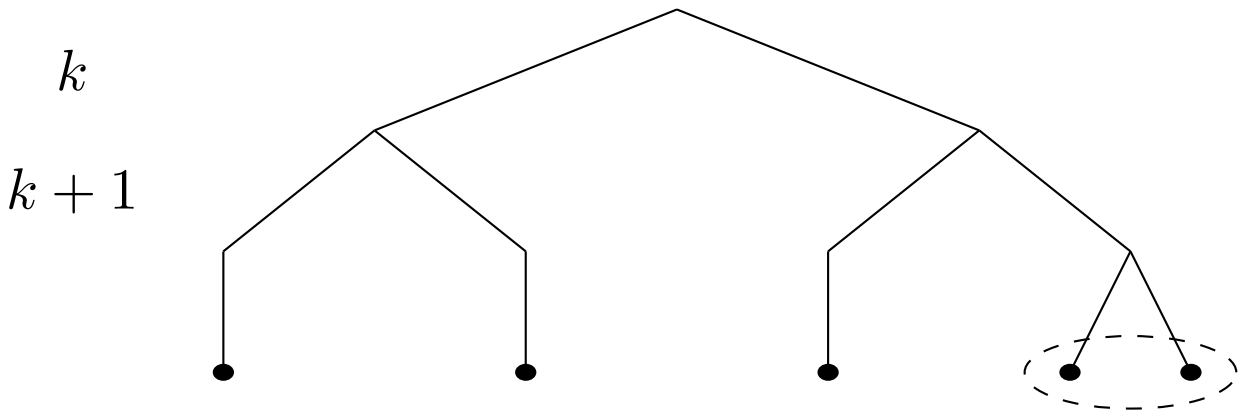
\begin{figure}[tbp]
\centering
\begin{tikzpicture}[yscale=0.8]
 \foreach \a in {-2,2} {
  \draw (0,3)--(\a,2);
  \foreach \b in {-1,1} \draw (\a,2)--(\a+\b,1);
 }
 \foreach \x/\y in {-3/-3,-1/-1,1/1,3/2.6,3/3.4} {
  \draw (\x,1)--(\y,0);
  \fill (\y,0) circle (2pt);
 }
 \draw[dashed] (3,0) ellipse (0.7 and 0.3);
 \node at (-4,2.5) {$k$};
 \node at (-4,1.5) {$k+1$};
\end{tikzpicture}
\caption{Here $M=5$ and $q=2$. All five points have the same first $k-1$ digits. There are four choices for the next two digits, so two points agree up to position $k+1$.}
\label{fig:subsums}
\end{figure}

To estimate $\Gamma(F)$ for $F\subset K(u)$, counting all
the cylinders of a given level may be very wasteful. For
instance, $F$ may lie in just one of them. Let $F$ have $M\ge3$ points
and let $k$ be the first position at which the digits of the
points of $F$ do not all agree. Thus $F$ is contained in one
cylinder of level $k-1$ and intersects both of its subcylinders
of level $k$. In particular,
\[
              \operatorname{diam}F\ge u_k-R_k\ge u_k/2.
\]
Choose the integer $q\ge1$ such that $2^q<M\le2^{q+1}$. There
are only $2^q$ choices for the digits in positions
$k,\ldots,k+q-1$. Hence two points of $F$ agree up to position
$k+q-1$ (see Figure~\ref{fig:subsums}), giving
\[
             \operatorname{gap}F\le R_{k+q-1}\le2u_{k+q}.
\]
Consequently
\[
       \log\frac{\operatorname{diam}F}{\operatorname{gap}F}
       \ge\log\frac{u_k}{u_{k+q}}-2\log2.
\]
Notice the distinction. The first estimate compares $2^n$ with
the number of intervals needed to cover the whole set at a
given scale. Here we have $2^q<M\le 2^{q+1}$, but we have no
control over $k$. We have to estimate the quotient
$u_k/u_{k+q}$ uniformly in $k$.

\begin{proposition}[A subset-sum set of logarithmic dimension zero]
\label{prop:zero-log-toral}
Let $a_n = 2^{2^n}$ and $w_n = 2^{-a_n}$ for $n \ge 1$, and let
$$
 K = \left\{\sum_{n = 1}^{\infty}\epsilon_nw_n:\epsilon_n \in \{0,1\}
             \text{ for all }n\ge1\right\}.
$$
Then $K$ is perfect and
$\overline{\dim}_{\mathrm B}^{\log}K = \dim_P^{\log}K = 0$.
For every nonempty relatively open subset $U$ of $K$ there are
finite sets $F_j\subseteq U$ with $\#F_j\to\infty$ and vectors
$v_j\in\mathbb R^{J_j}$ with $\rho(F_j,v_j)>0$ satisfying
\eqref{eq:toral-entropy-hypothesis}. Every finite set
$F \subset K$ with $\#F \ge 2$ satisfies
\begin{equation}\label{cor:zero-log-spacing-obstruction}
 \Gamma(F) = \frac{\#F}{\log\left(2+\frac{\operatorname{diam}F}{\operatorname{gap}F}\right)}
 \le\frac{2}{\log3}.
\end{equation}
Thus every nonempty relatively open subset of $K$ satisfies
the toral criterion and fails the finite-spacing criterion.
\end{proposition}

\begin{proof}
We take $u_n=w_n$ in the preceding discussion. Since
$a_{n+1}=a_n^2$ and $a_1=4$, we have
$w_{n+1}/w_n\le w_n^3\le16^{-3}$ for all $n\ge1$. In particular
\begin{equation}\label{cor:subsums-tail}
 R_n \le 2w_{n+1} < \frac{1}{2}w_n.
\end{equation}
Thus $K$ is a perfect compact set and a homothetic image of a
symmetric Cantor set. For $n\ge2$ and $w_{n+1}\le r<w_n$, we get
\[
 \frac{\log N(K,r)}{\log\log(1/r)}
 \le\frac{n\log2}{\log(a_n\log2)}
 =\frac{n\log2}{2^n\log2+\log\log2}\longrightarrow0
\]
as $n\to\infty$. By \eqref{eq:chain} all three logarithmic
dimensions vanish.

Let $U$ be a nonempty relatively open subset of $K$ and take
$x=\sum_{j=1}^\infty\epsilon_j w_j\in U$. Since the cylinder
of level $m$ containing $x$ has diameter $R_m$, by
\eqref{cor:subsums-tail} it is contained in $U$ for all
sufficiently large $m$. Fix such an $m$ and put
$c=\sum_{j=1}^m\epsilon_jw_j$. We need only those points of
this cylinder for which exactly three of the remaining digits
are equal to $1$. In fact, partition $\{m+1,m+2,\ldots\}$ into
three infinite sets $I_1,I_2,I_3$. Taking one index in each
gives
\[
  c+A_1+A_2+A_3\subseteq U,\qquad
  A_i=\{w_j:j\in I_i\}\quad\text{for all }1\le i\le3.
\]
Apply the proof of Corollary~\ref{cor:Bourgain-triple} to these
three sets and translate the resulting finite sets by $c$.
For each $t$ the corresponding configuration is translated by
$tcv$, so neither the separation nor the covering number in the
shape distance changes. This gives \eqref{eq:toral-entropy-hypothesis}
with finite subsets of $U$ of arbitrarily large cardinality.

It remains to prove \eqref{cor:zero-log-spacing-obstruction}.
For two points we have equality. If $M=\#F\ge3$, take $k,q$ as
above. We have
\[
   \log\frac{w_k}{w_{k+q}}=(a_{k+q}-a_k)\log2
                \ge a_k(4^q-1)\log2,
\]
since $a_{n+1}\ge4a_n$ for all $n\ge1$. The smallest possible
value of $a_k$ is $4$. Hence
\[
 \log\left(2+\frac{\operatorname{diam}F}{\operatorname{gap}F}\right)
 \ge\big(4(4^q-1)-2\big)\log2\ge2^q\log3.
\]
The last inequality follows from $4(4^q-1)-2\ge2^{q+1}$ for
all $q\ge1$. Now use $M\le2^{q+1}$.
\end{proof}

\begin{remark}[Sharpness of the finite-spacing argument at the endpoint]
\label{rem:endpoint}
In the proof of Theorem~\ref{thm:critical-covering} we obtained
finite sets $F\subseteq A$ with $\Gamma(F)$ arbitrarily large
when $\overline{\dim}_{\mathrm B}^{\log}A>1$. We show that
$\dim_H^{\log}A=1$ does not suffice, even if the Hausdorff
measure with gauge $h_1$ is positive.

In Proposition~\ref{prop:zero-log-toral} we had $2^n$ intervals
of level $n$ and $\log(1/w_n)=2^{2^n}\log2$. To make
$\log(1/w_n)$ comparable to the number of intervals, replace
$w_n$ by
\[
             b_n=2^{-2^{n+4}}\quad\text{for all }n\ge1.
\]
Then $b_{n+1}=b_n^2$ and $b_1=2^{-32}$, so we may take $u_n=b_n$
in the discussion preceding Proposition~\ref{prop:zero-log-toral}.
For $K=K(b)$ we claim that
\begin{equation}\label{eq:endpoint-example}
 N(K,r) \asymp \log\frac{1}{r}\text{ and }
 \dim_H^{\log}K = \dim_P^{\log}K = \overline{\dim}_{\mathrm B}^{\log}K = 1,
\end{equation}
and every finite set $F \subset K$ with $\#F \ge 3$ satisfies
\begin{equation}\label{eq:endpoint-obstruction}
 \log\frac{\operatorname{diam}F}{\operatorname{gap}F} \ge (\log2)\#F.
\end{equation}
To prove the assertion about $N(K,r)$, take $n\ge2$ and
$b_{n+1}\le r<b_n$. We have seen that
\[
 2^{n-1}\le N(K,r)\le2^n,\qquad
 2^{n+4}\log2<\log\frac1r\le2^{n+5}\log2,
\]
where the second pair of inequalities follows from our choice
of $b_n$. This also gives $\overline{\dim}_{\mathrm B}^{\log}K=1$.

For Hausdorff measure we have to allow the intervals in a cover
to be of different lengths. Give each of the two subintervals of
any interval of the construction half its mass, starting with
mass $1$ on $[0,R_0]$. Equivalently, let $\mu$ be the distribution
of $\sum_{j=1}^\infty\epsilon_jb_j$, where the digits are
independent and take the values $0$ and $1$ with equal probability.
Let $I$ be an interval of radius $0<r<b_2$ and take $n\ge2$
such that $b_{n+1}\le r<b_n$. At most one cylinder of level
$n-1$ intersects $I$. Each such cylinder has mass $2^{-(n-1)}$, so
\[
 \mu(I)\le 2^{-(n-1)}\le \frac{64\log2}{\log(1/r)}.
\]
In particular $\mu$ gives measure zero to singletons. Now take
any countable cover of $K$ by nonempty sets $U_i$ of sufficiently
small diameter. Their closed convex hulls $\widetilde U_i$ have
the same diameters. Applying the estimate to each of the
nondegenerate intervals, with $r=\operatorname{diam}U_i/2$,
and using $h_1(r)\le h_1(2r)$, we get
\[
  1\le\sum_i\mu(\widetilde U_i)
    \le64\log2\sum_i h_1(\operatorname{diam}U_i).
\]
Thus $\mathcal H^{h_1}(K)>0$. This implies $\dim_H^{\log}K\ge1$,
since $h_s(r)\ge h_1(r)$ for all $0<s<1$ and sufficiently small
$r$. The other dimension equalities follow from \eqref{eq:chain}.

For \eqref{eq:endpoint-obstruction} let $M=\#F\ge3$. With $k$
the first position at which the digits of the points of $F$ do
not all agree and $2^q<M\le2^{q+1}$, the same count as before
gives
\begin{align*}
 \log\frac{\operatorname{diam}F}{\operatorname{gap}F}
 &\ge \log\frac{b_k}{4b_{k+q}}\\
 &=\big(2^{k+4}(2^q-1)-2\big)\log2\ge M\log2.
\end{align*}
Indeed $k\ge1$ and $2^q-1\ge2^{q-1}\ge M/4$. For fixed $k$ the
expression in parentheses is now of the same order as $M$.
The lower bound is uniform in $k$, which is what we need to
rule out the finite-spacing hypothesis.
\end{remark}

In either example, once we have fixed a cylinder we can partition
the remaining digit positions into three infinite sets. Put a $1$
at one position from each set and zeros elsewhere in the tail.
As the three positions vary, the sums form a translate of the
sum of three infinite sets. Thus the argument in
Proposition~\ref{prop:zero-log-toral} also gives the toral
entropy condition on every nonempty relatively open subset of
the Cantor set in Remark~\ref{rem:endpoint}.

Can we do without the additive relations this entails?
For instance, can we exclude all solutions of
$x_1+x_2=x_3+x_4$ with $x_1,x_2,x_3,x_4$ distinct? We will
exclude all nontrivial rational relations among distinct points.

\begin{proposition}[A rationally independent example outside finite spacing]
\label{prop:independent-toral}
There exists a nonempty perfect compact set $K \subset \mathbb R$ with
the following properties.
\begin{enumerate}
\item For every nonempty relatively open subset $U$ of $K$ there
are finite sets $F_j\subseteq U$ with $\#F_j\to\infty$ and
vectors $v_j\in\mathbb R^{J_j}$ with $\rho(F_j,v_j)>0$ satisfying
\eqref{eq:toral-entropy-hypothesis}.
\item We have $\overline{\dim}_{\mathrm B}^{\log}K = \dim_P^{\log}K = 0$.
\item Every finite set $F \subset K$ with $\#F \ge 2$ satisfies
$\Gamma(F) \le \frac{2}{\log3}$.
\item The set $K$ is linearly independent over $\mathbb Q$, that is, no
nontrivial linear combination with rational coefficients of finitely
many distinct points of $K$ is zero.
\end{enumerate}
In particular, $K$ contains no affine copy of a set $A+B$ with
$\#A \ge 2$ and $\#B \ge 2$. Thus the toral entropy criterion can
hold on every nonempty relatively open subset of $K$ even when
the finite-spacing criterion fails and $K$ contains no such sumset.
\end{proposition}

\begin{proof}
Let us try to keep the finite sets used in the proof of
Proposition~\ref{prop:zero-log-toral}. Fixing one of the three
summands and taking two values of each of the others gives four
distinct points of the form $c,c+a,c+b,c+a+b$. This is already
too much, since
\[
                 c+(c+a+b)-(c+a)-(c+b)=0.
\]
We will use the sums as centers of intervals, then perturb the
centers so as to avoid a finite number of rational relations.
At the end of the construction we will choose a point of $K$ in
each of these intervals. We therefore have to allow for two
changes of position, the one due to moving the center and the
one due to choosing the final point.

How much can we perturb a finite set without losing the estimates
for the separation and the covering number? Fix
$F^0 = \{f_1^0,\ldots,f_M^0\}$, with $\#F^0 = M\ge2$, and
$v \in \mathbb R^J$ such that $\rho_0 = \rho(F^0,v) > 0$.
Put $\eta_0 = \rho_0/(1000J)$ and suppose that $F = \{f_1,\ldots,f_M\}$
satisfies
\[
 \gamma:=2\|v\|_\infty\max_i|f_i-f_i^0| \le \frac{\eta_0}{16}.
\]
For $1 \le t \le 2$ we have
$d_\infty(tf_iv,tf_i^0v) \le t\|v\|_\infty|f_i-f_i^0| \le \gamma$.
Hence if $i\ne k$, then
\[
 d_\infty(tf_iv,tf_kv)\ge d_\infty(tf_i^0v,tf_k^0v)-2\gamma
                         \ge \rho_0-2\gamma\ge\rho_0/2>0.
\]
In particular the $f_i$ are distinct and $\rho(F,v)\ge\rho_0/2$.

Suppose we have covered the configurations corresponding to $F^0$
by taking the parameters $t_1,\ldots,t_H$ and radius $\eta_0/4$
in the shape distance. We use the \emph{same} parameters for $F$.
Indeed, given $t$ take $t_i$ in this cover corresponding to $t$.
Since $d_H(C_u(F,v),C_u(F^0,v)) \le \gamma$ for $u = t,t_i$, we have
\begin{align*}
 d_{\mathrm{sh}}(C_t(F,v),C_{t_i}(F,v))
 &\le 2\gamma+d_{\mathrm{sh}}(C_t(F^0,v),C_{t_i}(F^0,v))\\
 &\le \frac{3\eta_0}{8} < \frac{\eta_0}{2}
 \le\frac{\rho(F,v)}{1000J}.
\end{align*}
Thus
\begin{equation}\label{cor:finite-witness-stability}
 \mathcal N_{\mathrm{sh}}\left(\{C_t(F,v):1 \le t \le 2\},
 \frac{\rho(F,v)}{1000J}\right)
 \le\mathcal N_{\mathrm{sh}}\left(\{C_t(F^0,v):1 \le t \le 2\},
 \frac{\eta_0}{4}\right).
\end{equation}

We index the intervals of the construction by words $\sigma$ in
$0$ and $1$ and write $I_\sigma$ for the interval of depth
$n = |\sigma|$. We start with a closed interval of length $0<r_0 \le 1/16$.
All intervals of depth $n$ will be closed of length $r_n>0$, where
\begin{equation}\label{cor:independent-lengths}
 r_n \le r_{n-1}^4\text{ and }\log\log\frac{1}{r_n} \ge (n+1)^2
\end{equation}
for $n \ge 1$. The first condition will be used for (3) and the
second one for (2). Notice that both allow us to decrease $r_n$
as much as we wish when we come to choose it.

Suppose $I_\sigma$ is an interval of depth $n-1$ with center
$c$ and length $r=r_{n-1}$. We put the centers of $I_{\sigma0}$
and $I_{\sigma1}$ within $r/100$ of
$c-r/4$ and $c+r/4$, respectively. Both children lie in $I_\sigma$
and the gap between them has length at least
\[
 r/2-2r/100-r_n \ge r/3.
\]

Suppose we have reached depth $d$ and are about to make the
$j$-th step of the construction. For $j=1$ we take $d=0$. Put
\[
 N_j = j+2,\qquad L = d+3N_j.
\]
For $n = d+1,\ldots,L-1$ put the centers exactly at the quarter
points and choose $r_n$ successively as in
(\ref{cor:independent-lengths}). For $n = L$ put the centers
provisionally at the quarter points and leave $r_L$ undecided.

In a fixed interval of depth $d$ the provisional centers of depth $L$
are
$$
 c_*+\sum_{h = 1}^{3N_j}\epsilon_hs_h
$$
with $\epsilon_h \in \{0,1\}$, where $s_h = \frac{1}{2}r_{d+h-1}$ and $c_*$
is the center obtained by going left at all $3N_j$ steps. Indeed,
at step $h$ the two possible displacements are $\pm r_{d+h-1}/4$,
which differ by $s_h$ (see Figure~\ref{fig:stages}).
\begin{figure}[htbp]
\centering
\begin{tikzpicture}[font=\small]
 \draw[line width=2.5pt] (0,2)--(10,2);
 
 \foreach \c/\s in {2.5/-,7.5/+} {
  \node[above] at (\c,2.1) {$c\s\frac{r_{n-1}}{4}$};
  
  \draw[line width=2.5pt] ({\c-0.6},1)--({\c+0.6},1);
  \foreach \e in {-0.3,0.3}
   \draw[line width=2.5pt] ({\c+\e-0.08},0)--({\c+\e+0.08},0);
 }
 \draw[<->] (3.1,0.65)--(6.9,0.65) node[midway,below]
  {$\ge\frac{r_{n-1}}{3}$};
\end{tikzpicture}
\caption{Three consecutive depths of the construction, not to scale. Children are centered at or near the quarter points of their parent.}
\label{fig:stages}
\end{figure}
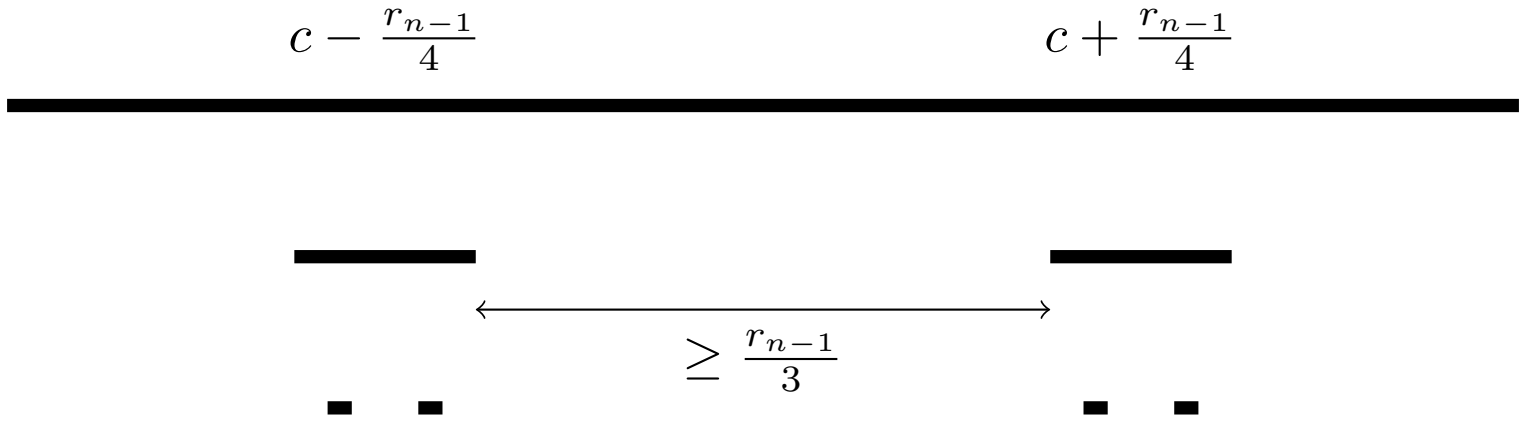
Choose one index in each of the three intervals of integers
$[1,N_j]$, $[N_j+1,2N_j]$ and $[2N_j+1,3N_j]$. Put $\epsilon_h=1$
at the three chosen indices and $\epsilon_h=0$ elsewhere.
The corresponding centers form the set
\[
 F^0 = c_*+\{s_a+s_b+s_c:
          1 \le a \le N_j < b \le 2N_j < c \le 3N_j\}.
\]
There are $M_j = N_j^3$ of them. We keep \emph{all} the intervals
in the construction, including those whose centers we did not
use here. By \eqref{cor:independent-lengths},
\[
 0<\frac{s_{h+1}}{s_h}=\frac{r_{d+h}}{r_{d+h-1}}
 \le r_{d+h-1}^3\le 16^{-3}<10^{-3}
               \quad\text{for all }1\le h<3N_j.
\]
Thus we can use the proof of Corollary~\ref{cor:Bourgain-triple}
with $s_h$ in place of $r_h$. Namely, take $J_j = 3N_j$ and
$v_j = (1/(10s_h))_{h = 1}^{J_j}$. We get $\rho(F^0,v_j) \ge 1/20$ and
\begin{equation}\label{cor:independent-grid}
 \log\mathcal N_{\mathrm{sh}}\left(\{C_t(F^0,v_j):1 \le t \le 2\},
 \frac{\rho(F^0,v_j)}{4000J_j}\right) \le CN_j^2\log(2+N_j)
\end{equation}
with an absolute constant $C$. Indeed, we have used
(\ref{eq:Bourgain-shape-entropy}) with
$\eta = \rho(F^0,v_j)/(4000J_j)$. Only $c_*$ depends on the interval
of depth $d$. This translation affects neither $\rho$ nor the
covering number in the shape distance, so the same $v_j$ works
in every such interval.

So far we have used the same displacements in all the intervals
of depth $d$. If we chose the intervals of depth $L$ about the
provisional centers, these centers would satisfy many rational
relations. We now move them independently. We have to do this in
all the intervals of depth $d$ at once, since the points in a
relation need not belong to the same one.

Put $\eta_0=\rho(F^0,v_j)/(1000J_j)$. Choose $\delta>0$ such that
\[
  \delta<r_{L-1}/100,\qquad 2\|v_j\|_\infty\delta<\eta_0/32.
\]
The first inequality allows us to move each center by less than
$\delta$ and still have the prescribed gaps between the intervals.
In the second we have allowed for a further change of less than
$\delta$ when we choose a point of $K$ in each interval.

To make the choice of centers, regard the $2^L$ provisional
centers as the coordinates of a point of $\mathbb R^{2^L}$.
We may choose the new point anywhere in the open cube of side
$2\delta$ about this point. We require
\begin{equation}\label{cor:independent-finite-relations}
 \sum_{i = 1}^ka_ic_i \ne 0
\end{equation}
for all $1\le k\le j$, all choices of $k$ distinct new centers
$c_1,\ldots,c_k$ and all integers $a_1,\ldots,a_k$, not all zero,
with $|a_i|\le j$ for all $1\le i\le k$. Each equality we want
to avoid defines a proper hyperplane. We have only finitely many
of them and their union has measure zero, so we can choose our
point in the cube outside this union.

How small do we now have to take $r_L$? Let $\alpha$ be the
minimum of the absolute values of the sums in
\eqref{cor:independent-finite-relations} for the centers just
chosen. We have $\alpha>0$. If we replace each $c_i$ by any
point $x_i$ of the closed interval of length $r_L$ about $c_i$,
\[
 \left|\sum_{i=1}^k a_ix_i-\sum_{i=1}^k a_ic_i\right|
          \le \frac{r_L}{2}\sum_{i=1}^k|a_i|
          \le \frac{j^2r_L}{2}.
\]
So we choose $r_L$ satisfying \eqref{cor:independent-lengths}
with $r_L/2<\min\{\alpha/j^2,\delta\}$. None of the sums
$\sum_{i=1}^k a_i x_i$ can vanish for any such choice of the
$x_i$. Also, each $x_i$ is at distance
less than $2\delta$ from the corresponding \emph{provisional}
center. Since $2\|v_j\|_\infty(2\delta)<\eta_0/16$, we can use
\eqref{cor:finite-witness-stability}. This finishes step $j$.

Put
\[
 K = \bigcap_{n \ge 0}\bigcup_{|\sigma| = n} I_\sigma.
\]
This is a nonempty perfect compact set since each interval has
two disjoint children and $r_n \to 0$. To check (4), suppose that
$\sum_{i = 1}^k a_ix_i = 0$ for distinct $x_i \in K$, where, clearing
denominators, we may take $a_i \in \mathbb Z$. Choose
$j \ge \max\{k,|a_1|,\ldots,|a_k|\}$ large enough that the $x_i$
belong to different intervals at the end of step $j$. By the
choice of $r_L$ we must have $a_i = 0$ for all $i$.

Every interval has descendants at all subsequent depths and
therefore intersects $K$ by compactness. Given a nonempty relatively open
subset $U$ of $K$, take $x\in U$. Since $r_n\to0$, for some $\sigma$
we have $x\in K \cap I_\sigma \subset U$. For every sufficiently large
$j$ we have $d > |\sigma|$. Take any one of the intervals of depth
$d$ in $I_\sigma$. Of its $2^{3N_j}$ descendants at depth $L$ take
the $N_j^3$ corresponding to $F^0$, and choose a point of $K$ in
each of them. For the set $F_j \subset U$ of these points we have
$\rho(F_j,v_j) \ge 1/40$ and, by (\ref{cor:finite-witness-stability})
and (\ref{cor:independent-grid}),
$$
 \log\mathcal N_{\mathrm{sh}}\left(\{C_t(F_j,v_j):1 \le t \le 2\},
 \frac{\rho(F_j,v_j)}{1000J_j}\right)
 \le CN_j^2\log(2+N_j) = o(N_j^3).
$$
This proves (1). As for (2), if $r_n \le r < r_{n-1}$ with $n\ge2$, then
$N(K,r) \le 2^n$, so by (\ref{cor:independent-lengths})
\[
 \frac{\log N(K,r)}{\log\log(1/r)}
 \le\frac{n\log2}{\log\log(1/r_{n-1})}
 \le\frac{\log2}{n}.
\]
Now apply (\ref{eq:chain}).

For (3), let $F \subset K$ have $M \ge 3$ points, the case $M = 2$ being an
equality as before. Let $k$ be the smallest depth at which the points
of $F$ do not all lie in the same interval, and let $q$ be the integer
with $2^q < M \le 2^{q+1}$. The set $F$ lies in one interval of depth
$k-1$ and intersects both of its children, so
$\operatorname{diam}F \ge \frac{r_{k-1}}{3}$. This interval has $2^q$
descendants of depth $k+q-1$, so two points of $F$ lie in the same one
of them, and $\operatorname{gap}F \le r_{k+q-1} \le r_{k-1}^{4^q}$. By
(\ref{cor:independent-lengths}),
$$
 \log\left(2+\frac{\operatorname{diam}F}{\operatorname{gap}F}\right)
 \ge(4^q-1)\log\frac{1}{r_{k-1}}-\log3
 \ge(4^q-1)\log16-\log3 \ge 2^q\log3,
$$
and so $\Gamma(F) \le \frac{2}{\log3}$.

Finally, suppose that $\lambda(A+B)+u \subset K$, $\lambda \ne 0$.
Take $a_1 < a_2$ in $A$ and $b_1 < b_2$ in $B$. Writing
$x_{ij} = \lambda(a_i+b_j)+u$, we have
\[
 x_{11}+x_{22} = x_{12}+x_{21}.
\]
The two points on the left are distinct and both points on the
right lie strictly between them. Thus, whether $x_{12} = x_{21}$ or
not, we have a nontrivial integer relation among distinct points
of $K$, contradicting (4).
\end{proof}

\section*{AI assistance}
The authors used ChatGPT and Claude to assist with the organization
and exposition of the manuscript. The authors take full responsibility
for the content.

\end{document}